\documentclass[11pt]{amsart}
\usepackage[T1]{fontenc}
\usepackage{lmodern,amsmath,amssymb,amsthm,mathtools,mathrsfs}
\usepackage[a4paper,margin=25mm]{geometry}
\usepackage{microtype,booktabs,enumitem}
\usepackage[colorlinks=true,linkcolor=blue,citecolor=blue,urlcolor=blue]{hyperref}
\allowdisplaybreaks
\numberwithin{equation}{section}
\newtheorem{theorem}{Theorem}[section]
\newtheorem{proposition}[theorem]{Proposition}
\newtheorem{lemma}[theorem]{Lemma}
\newtheorem{corollary}[theorem]{Corollary}
\theoremstyle{remark}\newtheorem{remark}[theorem]{Remark}
\newcommand{\F}{\mathbb F}
\newcommand{\Q}{\mathbb Q}
\newcommand{\GL}{\operatorname{GL}}
\newcommand{\Sp}{\operatorname{Sp}}
\newcommand{\Tr}{\operatorname{Tr}}
\newcommand{\Sym}{\operatorname{Sym}}
\newcommand{\Hom}{\operatorname{Hom}}
\newcommand{\rad}{\operatorname{rad}}
\newcommand{\ct}{\operatorname{ct}}
\newcommand{\cH}{\mathcal H}
\newcommand{\cX}{\mathcal X}
\newcommand{\cD}{\mathcal D}
\newcommand{\cN}{\mathcal N}
\newcommand{\Fix}{\operatorname{Fix}}
\title[Semilinear symplectic splitting subspaces]{Semilinear symplectic splitting subspaces and self-adjoint matrix atoms}
\author{Tomoya Hayata}
\address[Tomoya Hayata]{Keio University School of Medicine,
4-1-1 Hiyoshi, Kohoku-ku, Yokohama, 223-8521, Japan}
\address[Tomoya Hayata]{RIKEN Center for Interdisciplinary Theoretical
and Mathematical Sciences (iTHEMS), RIKEN, Wako 351-0198, Japan}
\email{hayata@keio.jp}
\author{Takahiro Tsushima}
\address[Takahiro Tsushima]{Keio University School of Medicine,
4-1-1 Hiyoshi, Kohoku-ku, Yokohama, 223-8521, Japan}
\email{tsushima@keio.jp}
\makeatletter
\@ifundefined{subjclassname@2020}{%
  \@namedef{subjclassname@2020}{\textup{2020} Mathematics Subject Classification}%
}{}
\makeatother
\thanks{The first author was supported by JSPS KAKENHI Grant Number
JP24K00630 and JST COI-NEXT Grant Number JPMJPF2221.
The second author was supported by JSPS KAKENHI Grant Number JP25K06959.}
\date{}
\begin{document}
\begin{abstract}
Let \(K=\F_{P^H}\) and let \(T\) be a semilinear symplectic map
on a \(2rs\)-dimensional space over \(K\), with semilinearity
given by a generator of \(\operatorname{Gal}(K/\F_P)\).
We count the \(s\)-dimensional subspaces whose iterates $W,TW,\ldots,T^{2r-1}W$ give a direct-sum decomposition and whose first $r$ blocks span a Lagrangian. When \(T^H\) has
irreducible characteristic polynomial over \(\F_P\), the
count is independent of that polynomial and admits an explicit
formula for each parity of \(H\), in every characteristic.
The splitting condition becomes a relative-position condition
on partial flags. A length-additive identity relating a signed
block rotation to the longest Weyl group element reduces its
parabolic Hecke trace to an ordinary Weyl group trace.
A symplectic frame correspondence then gives the size of every
irreducible reduced-norm fiber in a self-adjoint skew matrix
family of arbitrary matrix size and even polynomial degree,
with the invertible outer coefficient varying. We deduce the
total atom count, including after substitution \(t=x^n\), and
give a signed-cycle product formula for scalar squarefree norm
fibers.
\end{abstract}
\maketitle

\section{Introduction}
A splitting subspace for a linear map is a subspace whose
successive images give a direct-sum decomposition.
Chen and Tseng \cite{ChenTseng} proved the splitting-subspace
conjecture for irreducible linear maps. Prasad and Ram
\cite{PRsplit} counted half-dimensional splitting subspaces
for arbitrary linear maps and related their enumeration to the
Touchard--Riordan formula. We investigate the corresponding
count for a semilinear symplectic map with an additional
incidence condition on the first half of the decomposition.

\subsection{The symplectic splitting count}
Let \(K=\F_Q\), where \(Q=P^H\) and \(P\) is a prime power.
Fix a generator \(\tau\) of \(\operatorname{Gal}(K/\F_P)\).
For positive integers \(s,r\) put \(N=rs\) and
\(a=(2r-1)\binom{s}{2}\). Let \(V\) be a symplectic space
of dimension \(2N\) over \(K\), and let \(T\) be a
\(\tau\)-semilinear symplectic map. Assume that the
characteristic polynomial \(G\in\F_P[Z]\) of \(T^H\) is
irreducible over \(\F_P\). Let \(\cX_{s,r}(T)\) be the
set of \(s\)-dimensional \(K\)-subspaces \(W\) satisfying
\[
 V=\bigoplus_{i=0}^{2r-1}T^iW,
 \qquad \bigoplus_{i=0}^{r-1}T^iW\text{ is Lagrangian}.
\]
Theorem~\ref{thm:geometric}, together with the generator argument
in Section~\ref{sec:generator}, gives
\[
 \#\cX_{s,r}(T)=Q^a
 \begin{cases}
 Q^N+1,&H\text{ odd},\\[1mm]
 \displaystyle\frac{(Q^N-1)(Q^s-(-1)^s)}{Q^s-1},&H\text{ even}.
 \end{cases}
\]
The quotient $(Q^N-1)/(Q^s-1)$ is the finite sum
$\sum_{j=0}^{r-1}Q^{sj}$. The answer depends on $P,H,s,r$, but
not on the chosen irreducible norm polynomial $G$.
For \(r=1\) the conditions say that \(W\) is Lagrangian and
\(TW\) is transverse to it. For arbitrary \(r\), the successive
sums
\[
 U_i=\bigoplus_{j=0}^{i-1}T^jW,\qquad 1\le i\le r,
\]
form a partial isotropic flag. Its relative position with its
\(T\)-image is represented by a signed block rotation \(w\).
Writing \(w_J\) for the longest element of the parabolic
subgroup and \(w_0\) for the longest element of the Weyl group,
we obtain the length-additive identity \(w^r w_J=w_0\).
On parabolic invariants, this identity controls the dependence
of the Hecke trace on the deformation parameter. The remaining
trace is an ordinary Weyl group calculation at parameter one.
This reduction explains why a single formula can treat all
values of $s$ and $r$.

\subsection{Application to self-adjoint matrix atoms}
We work in
$M_s(K[t^{\pm1};\tau])$, where $tc=\tau(c)t$, and consider
\[
 L=A+\sum_{j=1}^r
       \bigl(B_jt^j+\tau^{-j}(B_j^{\mathsf T})t^{-j}\bigr),
 \qquad A=A^{\mathsf T},\quad B_r\in\GL_s(K).
\]
All coefficients vary independently subject to these conditions;
the matrices $B_j$ with $j<r$ are unrestricted. The involution
fixing the coefficient field, transposing matrices, and sending
$t$ to $t^{-1}$ makes $L$ self-adjoint. We count the tuples for
which $F=Lt^r$ is an atom in the full matrix polynomial ring.
The factors are not required to be self-adjoint, and distinct
coefficient tuples are counted separately.

The frame-to-polynomial dictionary is related to the general-linear construction of Aggarwal--Ram \cite[Theorem~3.2]{AggarwalRam}; here the additional alternating Gram matrix recovers the self-adjoint coefficients. An ordered basis of $W$ translates this geometric count into
a count of polynomial coefficients. More precisely,
Proposition~\ref{prop:frame} proves
\[
 \#\{F:G_F=G\}
 =\frac{|\GL_s(Q)|}{P^N+1}\,\#\cX_{s,r}(T),
\]
where $G_F$ is the monic reduced norm, equivalently the
characteristic polynomial of $T_F^H$ on the presentation module.
Theorem~\ref{thm:main} therefore evaluates every irreducible norm
fiber and then the total atom count. Uniform norm fibers without the self-adjoint constraint were studied by Le Borgne \cite{LeBorgne}. Here uniformity is a consequence
of the geometric formula and the constant frame multiplicity;
it is not an additional assumption on the coefficient fibers.

Theorem~\ref{thm:original} treats a further arithmetic condition.
After $t=x^n$ in $\F_{p^h}[x;\sigma]$, with $\sigma(c)=c^p$,
an atom in the $t$-subring may factor in the larger ring.
A divisor sum selects exactly the norm fibers that survive
coefficient-field descent and power substitution. Multiplying
that number by the common fiber size gives the total in the
original variable. Here the base $p$ may be any prime power.

The frame correspondence is established in Section~\ref{sec:frames}
by constructing an alternating form on the presentation module and
recovering the coefficients from an ordered splitting frame. The
simple-module and reduced-norm theory is developed by Caruso and
Le Borgne \cite{CLB}. Lang--Shintani descent identifies the relevant
semilinear symplectic class with a regular elliptic class over $\F_P$;
its centralizer accounts for the denominator in \eqref{eq:frame}.

\subsection{Flag traces and the block Hecke calculation}
The partial-flag incidence condition described above allows us to
separate the count into semilinear traces on principal-series
multiplicity spaces and Hecke traces on parabolic invariants.

The full-flag comparison is due to Digne--Michel
\cite[Ch.~III, Theorem~3.5]{DM85}, in the trace form of
\cite[proof of Theorem~1.6]{Geck}. In split symplectic type the
Frobenius phases are signs at every field size by \cite[Proposition~2.4.4]{Asai}. Thus, in even degree the
coefficients are Weyl character values and in odd degree
they are principal-series values at the norm. We evaluate
the latter by the Fourier matrices of Lusztig families.
The scalar appendix also gives an independent point count
using Lusztig's Coxeter cohomology \cite{Lusztig}.
All these uses concern ordinary split Frobenius, including
in characteristic two.

The braid identity below is an instance of the good-element method of Geck--Michel \cite{GeckMichel}; the incidence model belongs to the framework of parabolic Deligne--Lusztig varieties \cite{DMparabolic}. The block rotation $w$ acts on the invariants for $W_J=S_s^r$.
The length-additive identity
\[
 T_w^rT_{w_J}=T_{w_0}
\]
reduces its Hecke traces to explicit powers of $Q$ and ordinary
Weyl group traces. The central action of the longest element
is computed using the Murphy content eigenvalues
\cite{Mathas}. The resulting traces are paired with the semilinear
coefficients before the frame correspondence yields the
coefficient counts. Thus the general Hecke machinery
is an established input; the present proof supplies the
specific incidence translation and trace evaluations needed
for this self-adjoint family.

\subsection{Specializations and the scope of the result}
The scalar specialization also addresses the conjectures in
Tsushima's earlier preprint \cite[Conjectures~7.1 and~7.3]{TsushimaZenodo}.
For odd extension degree in odd characteristic it gives the quartic formula attributed to
Conjecture~7.3. It proves the divisibility assertion of
Conjecture~7.1 when the extension degree is odd and coprime
to the scalar half-degree, while an even extension degree gives
a counterexample to the parity-free divisibility assertion with the normalization specified below.
Corollary~\ref{cor:zenodo-conjectures} and
Remark~\ref{rmk:zenodo-even-counterexample} give the formulas
and the distinction between these cases. The general counting formulas hold also in characteristic two; only
the comparison with those earlier conjectures is restricted to odd
characteristic.

Here all independent self-adjoint coefficients vary.
The specialization $s=1$ gives scalar families of arbitrary
even degree, while $r=1$ gives quadratic matrix families of
arbitrary size. Fixing the outer coefficient to the identity
imposes an additional mixed Gram-matrix condition, so the
corresponding fiber size cannot in general be obtained simply by
dividing the variable-outer-coefficient count by $|\GL_s(Q)|$.
The $r=1$ specialization counts transverse Lagrangians rather
than determining their complete intersection distribution.

Appendix~\ref{app:scalar} gives an independent scalar proof via
symplectic cyclic vectors and the Coxeter cyclic-line model.
All characteristics are allowed unless a subsection explicitly
restricts to odd characteristic. The outer coefficient is required
to be invertible. In characteristic two, symmetric coefficients
still mean all symmetric matrices, including those with nonzero
diagonal; the auxiliary symplectic forms are alternating forms.

\subsection{Organization}
Section~\ref{sec:main} states the counting theorems.
Section~\ref{sec:frames} constructs the alternating form, proves
the atomicity criterion, and establishes the frame formula.
Sections~\ref{sec:traces} and~\ref{sec:hecke} determine the
semilinear and Hecke traces, respectively.
Section~\ref{sec:evaluation} combines them to prove the geometric
count. Section~\ref{sec:generator} handles arbitrary generators
and completes the coefficient count, while
Section~\ref{sec:original-proof} proves the original-variable
formula. Section~\ref{sec:specializations} gives specializations,
scalar recurrences, and examples. The direct scalar proof is
collected in Appendix~\ref{app:scalar}.

\section{The counting theorems}\label{sec:main}
Let $P$ be a prime power, $s,r,H\geq1$, and put
\[
 Q=P^H,\qquad K=\F_Q,\qquad N=rs,\qquad
 a=(2r-1)\binom{s}{2}.
\]
Let $\tau$ generate $\operatorname{Gal}(K/\F_P)$, and let
$R=K[t;\tau]$, with $tc=\tau(c)t$. Automorphisms of $K$ act
entrywise on matrices. We consider
\begin{equation}\label{eq:family}
 F(t)=At^r+\sum_{j=1}^r
 \left(B_jt^{r+j}+\tau^{-j}(B_j^{\mathsf T})t^{r-j}\right),
\end{equation}
where $A\in\Sym_s(K)$, $B_j\in M_s(K)$ for $j<r$, and
$B_r\in\GL_s(K)$. All these coefficients vary independently.
The involution on the Laurent matrix ring is
\[
 (Ct^j)^\dagger=\tau^{-j}(C^{\mathsf T})t^{-j}.
\]
Thus $F=Lt^r$ with $L^\dagger=L$.
An atom is a nonzero nonunit which is not a product of two nonunits
in the full matrix ring $M_s(R)$. Factors need not be self-adjoint.
We count coefficient tuples, without quotienting by changes of basis.
There are $|\GL_s(Q)|Q^{(r-1)s^2+s(s+1)/2}$ tuples in total.

The row presentation module of $F$ is
\[
 M_F=R^{1\times s}/(R^{1\times s}F).
\]
It has dimension $2N$ over $K$. Multiplication by $t$ induces an
invertible $\tau$-semilinear map $T_F$. Define its normalized norm by
\begin{equation}\label{eq:norm}
 G_F(Z)=\det(ZI-T_F^H)\in\F_P[Z].
\end{equation}
This is also the monic normalization of the reduced norm.

Put
\begin{equation}\label{eq:Psi}
 \Psi_{s,r}(Q,H)=
 \begin{cases}
 Q^{rs}+1,&H\text{ odd},\\[1mm]
 \displaystyle\frac{(Q^{rs}-1)(Q^s-(-1)^s)}{Q^s-1},&H\text{ even}.
 \end{cases}
\end{equation}
The quotient $(Q^{rs}-1)/(Q^s-1)=\sum_{j=0}^{r-1}Q^{sj}$
is a polynomial.

\begin{theorem}[Uniform fibers and total count]\label{thm:main}
For each monic irreducible self-reciprocal polynomial
$G\in\F_P[Z]$ of degree $2N$, the number of tuples in
\eqref{eq:family} with $G_F=G$ is
\begin{equation}\label{eq:fiber}
 {\displaystyle
 \cD_{s,r}(P,H)=
 \frac{|\GL_s(Q)|Q^{(2r-1)\binom{s}{2}}}{P^{rs}+1}
 \Psi_{s,r}(Q,H).}
\end{equation}
Every tuple in these fibers is an atom, and every atom belongs to
one of these fibers. Hence the total number of atoms is
\begin{equation}\label{eq:total}
 {\displaystyle
 S_P(2rs)\,\cD_{s,r}(P,H),\qquad
 S_P(2N)=\frac1{2N}
 \sum_{\substack{e\mid N\\e\text{ odd}}}\mu(e)(P^{N/e}-\epsilon_P).}
\end{equation}
Here $\epsilon_P=1$ if $P$ is odd and $\epsilon_P=0$ if $P$ is even.
These formulas hold for every generator $\tau$, not just $c\mapsto c^P$.
\end{theorem}

The classical count $S_P(2N)$ is the self-reciprocal irreducible polynomial count of Carlitz and Meyn--G\"otz \cite{MeynGotz}. Uniformity here concerns irreducible norms; non-squarefree norms are not classified in this paper. For clarity, the two independent parameters have different roles:
$s=1$ is the scalar family of degree $2r$, whereas $r=1$ is the
quadratic matrix family of size $s$.
The identity $|\GL_s(Q)|=Q^{\binom{s}{2}}\prod_{i=1}^s(Q^i-1)$
gives the alternative fiber formula
\begin{equation}\label{eq:product}
 \cD_{s,r}(P,H)=
 \frac{Q^{rs(s-1)}\prod_{i=1}^s(Q^i-1)}{P^{rs}+1}
 \Psi_{s,r}(Q,H).
\end{equation}

\subsection{The original variable}
Let $p$ be a prime power, let $h,n\geq1$, and set
\[
 K=\F_{p^h},\quad \sigma(c)=c^p,\quad
 d=\gcd(n,h),\quad m=n/d,\quad H=h/d,\quad P=p^d,\quad Q=p^h.
\]
The substitution is $t=x^n$, so $\tau=\sigma^n$.
For $N=rs$, define $B_{N,d,m}(p)=0$ if $m$ is even. If $m$ is odd, set
\begin{equation}\label{eq:arithmetic}
 B_{N,d,m}(p)=\frac{\varphi(m)}{2Nm}
 \sum_{\substack{e\mid Nd,\ e\text{ odd}\\
                 \gcd(e,m)=1\\
                 \rad(m)\mid p^{Nd/e}+1}}
 \mu(e)\bigl(p^{Nd/e}+1-\delta_p\mathbf1_{m=1}\bigr),
\end{equation}
where $\rad(1)=1$, $\varphi$ is Euler's totient function, and
$\delta_p=\gcd(2,p-1)=1+\epsilon_p$ counts the self-inverse
elements of a norm-one group.

\begin{theorem}[Original-variable total]\label{thm:original}
The number of atoms
\begin{equation}\label{eq:original-family}
 Ax^{nr}+\sum_{j=1}^r
 \left(B_jx^{n(r+j)}+\sigma^{-nj}(B_j^{\mathsf T})x^{n(r-j)}\right)
\end{equation}
in $M_s(K[x;\sigma])$, with the same coefficient conditions as above, is
\begin{equation}\label{eq:original-total}
 {\displaystyle
 B_{rs,d,m}(p)\,
 \frac{|\GL_s(p^h)|(p^h)^{(2r-1)\binom{s}{2}}}{p^{rsd}+1}
 \Psi_{s,r}(p^h,h/d).}
\end{equation}
It vanishes if $m$ is even or $\rad(m)\nmid p^{rsd}+1$.
If $n\mid h$, the arithmetic multiplier is $nS_p(2rsn)$.
\end{theorem}

The proofs occupy the rest of the paper. The algebraic correspondence
is established first. We then compute the relevant partial-flag count,
including the semilinear trace and Hecke calculations, before treating
constant-field descent and the substitution.

\section{Block companions and symplectic frames}\label{sec:frames}
Write $q(t)=B_r^{-1}F(t)=\sum_{i=0}^{2r}q_it^i$, with
$q_{2r}=I_s$. In the cyclic block basis
$e,Te,\ldots,T^{2r-1}e$ of the row presentation module, the matrix of
$T=C\tau$ has identity blocks immediately below the diagonal and last
block column $-q_0^{\mathsf T},\ldots,-q_{2r-1}^{\mathsf T}$.
Here $e$ denotes the ordered list of the $s$ constant generators.

\begin{lemma}[Explicit alternating form]\label{lem:form}
Define a $2r$ by $2r$ block matrix $\Omega$ by
\begin{equation}\label{eq:Omega}
 \Omega_{ij}=\tau^{i-r}(B_{j-i})
 \quad\text{if }0\leq i<r\leq j<2r,\ j-i\leq r,
\end{equation}
set the other blocks in the upper-right quadrant to zero, put zero
blocks in the two diagonal quadrants, and impose
$\Omega_{ji}=-\Omega_{ij}^{\mathsf T}$.
Then $\Omega$ is invertible, and $J=-\Omega^{-1}$ satisfies
\begin{equation}\label{eq:symplectic}
 C^{\mathsf T}JC=\tau(J).
\end{equation}
In particular, $T$ preserves a nondegenerate alternating form
semilinearly. The first $r$ cyclic blocks span a Lagrangian subspace.
\end{lemma}
\begin{proof}
The upper-right block of $\Omega$ is lower triangular, with
invertible diagonal blocks $\tau^{i-r}(B_r)$, $0\leq i<r$.
Thus $\Omega$ is invertible and alternating. Its inverse has the
same two zero diagonal quadrants, and its upper-right block is
upper triangular.

Here is a direct verification of invariance which also records all
coefficient restrictions. Write $F_i=B_rq_i$. We have
\[
 \tau(\Omega_{r-1,2r-1})=B_r,
 \qquad \Omega_{i,2r-1}=0\quad(i\ne r-1).
\]
With missing negative-index blocks interpreted as zero,
write $C=S-U$ with
$S_{ij}=\mathbf1_{i=j+1}I_s$ and
$U_{i,2r-1}=q_i^{\mathsf T}$ its only possibly nonzero
column blocks. In $S\tau(\Omega)S^{\mathsf T}$ the
$(i,j)$ block is $\tau(\Omega_{i-1,j-1})$.
The term $U\tau(\Omega)U^{\mathsf T}$ vanishes because
$\Omega_{2r-1,2r-1}=0$. The two cross terms with their
minus signs are
\[
 -q_i^{\mathsf T}\tau(\Omega_{2r-1,j-1})
       =\mathbf1_{j=r}F_i^{\mathsf T},\qquad
 -\tau(\Omega_{i-1,2r-1})q_j=-\mathbf1_{i=r}F_j.
\]
This gives the recurrence
\begin{equation}\label{eq:Omega-recurrence}
 (C\tau(\Omega)C^{\mathsf T})_{ij}
 =\tau(\Omega_{i-1,j-1})
   -\mathbf1_{i=r}F_j+\mathbf1_{j=r}F_i^{\mathsf T}.
\end{equation}
Away from row and column $r$, this equals $\Omega_{ij}$ by
\eqref{eq:Omega}. On those row and column blocks, equality says
precisely
\[
 F_{r+j}=B_j,\quad F_{r-j}=\tau^{-j}(B_j^{\mathsf T})
 \ (1\leq j\leq r),\qquad F_r=F_r^{\mathsf T}.
\]
These are the defining relations of the family. Therefore
$C\tau(\Omega)C^{\mathsf T}=\Omega$. Inverting this equality yields
\eqref{eq:symplectic}. The stated Lagrangian property follows from
the zero upper-left quadrant of $J$.
\end{proof}

\begin{lemma}[Atomicity criterion]\label{lem:atom}
The matrix $F$ is an atom if and only if $M_F$ is simple, equivalently
if and only if $G_F$ is irreducible over $\F_P$.
\end{lemma}
\begin{proof}
The skew polynomial ring is a left and right principal ideal domain.
An intermediate submodule between $R^{1\times s}F$ and
$R^{1\times s}$ is free of rank $s$, and choosing a basis factors $F$
into two square matrices. The intermediate submodule is proper at both
ends exactly when both factors are nonunits. Conversely a nontrivial
factorization gives such a submodule. This proves the first equivalence.

Since $q_0$ is invertible, $t$ acts invertibly on the finite-dimensional
module. We may work in $\Lambda=K[t,t^{-1};\tau]$, whose center is
$\F_P[Z,Z^{-1}]$, $Z=t^H$. For every irreducible $f_0\ne Z$, the cyclic
central simple algebra $\Lambda/(f_0(Z))$ splits over its finite center:
\[
 \Lambda/(f_0(Z))\simeq M_H(\F_P[Z]/f_0).
\]
Its simple module has $K$-dimension $\deg f_0$.
To see the splitting, put $k_0=\F_P[Z]/(f_0)$
and extend scalars to an algebraic closure of $k_0$.
The coefficient algebra becomes diagonal matrices with $H$
primitive idempotents. The operator $t$ cyclically permutes
them with an invertible wrap-around entry given by $Z$.
Products of those idempotents and powers of the shift
supply every matrix unit up to a nonzero scalar. Both
algebras have dimension $H^2$, giving an isomorphism after
base change. Hence the original quotient is central simple;
over its finite center it splits by Wedderburn's little
theorem. A simple module has $k_0$-dimension $H$, so its
$\F_P$-dimension is $H\deg f_0$. Restricting to $K$ gives
$K$-dimension $\deg f_0$. The characteristic
polynomial of $Z$ on it has coefficients in $\F_P$, since the
invertible semilinear $t$-action commutes with $Z$. Its roots
are roots of $f_0$ and its degree is $\deg f_0$, so it is $f_0$ itself.
This does not require $f_0$ to remain irreducible over $K$. A composition series therefore
expresses $G_F$ as the product of the polynomials attached to the
simple factors. It is irreducible precisely for a simple module.
The reduced-norm identification follows by diagonal reduction
over the Euclidean skew polynomial ring and the scalar
characteristic-polynomial formula in \cite[Lemma~2.1.15 and Proposition~2.1.17]{CLB}.
The scalar quotients' characteristic polynomials and reduced
norms multiply. Polynomially invertible row and column operations
have reduced norms that are units of $\F_P[Z]$, so they introduce
only a nonzero constant, removed by monic normalization.
This completes both the atomicity criterion and the identification
with the monic reduced norm.
\end{proof}

\begin{remark}[Norm conventions and other degrees]
\label{rmk:norm-conventions}
The coefficients of $G_F$ lie in the fixed field $\F_P$:
writing $T_F=C\tau$ and $S=T_F^H$, the identity $T_FS=ST_F$
gives $C\tau(S)=SC$, so $S$ and $\tau(S)$ are conjugate.
Moreover, Lemma~\ref{lem:form} makes $T_F^H$ a linear symplectic
isometry. Its characteristic polynomial is therefore
self-reciprocal. These facts explain the norm conventions
used in the statement of the counting theorem.

The atomicity and norm argument above applies in any positive
polynomial degree with invertible leading and constant matrix
coefficients. It does not require the particular self-adjoint
coefficient pattern. We use this general form of the criterion
in the original variable below; the alternating form is specific
to the self-adjoint family.
\end{remark}

Let $(V,B,T)$ now be a semilinear symplectic space of dimension $2N$,
with irreducible norm characteristic polynomial $G$. Define
\begin{equation}\label{eq:X}
 \cX_{s,r}(T)=\left\{W\subset V:
 \begin{array}{l}
 \dim_K W=s,\quad V=\bigoplus_{i=0}^{2r-1}T^iW,\\
 \bigoplus_{i=0}^{r-1}T^iW\text{ is Lagrangian}
 \end{array}\right\}.
\end{equation}

\begin{proposition}[Frame formula]\label{prop:frame}
For each such $G$ there is a single semilinear symplectic isomorphism
class, with centralizer of order $P^N+1$. Its fiber satisfies
\begin{equation}\label{eq:frame}
 \#\{F:G_F=G\}=\frac{|\GL_s(Q)|}{P^N+1}\,\#\cX_{s,r}(T).
\end{equation}
\end{proposition}
\begin{proof}
First take $\tau(c)=c^P$. Lang--Shintani descent identifies twisted
conjugacy classes in $\Sp_{2N}(Q)$ with conjugacy classes in
$\Sp_{2N}(P)$ and preserves centralizers; see \cite{DM85,DMbook}.
An irreducible self-reciprocal $G$ gives one regular elliptic class.
Its centralizer is the norm-one group in $\F_{P^{2N}}^\times$,
of order $P^N+1$. Existence and uniqueness can also be seen by writing
its invariant alternating forms as
$\Tr_{\F_{P^{2N}}/\F_P}(\eta uv^{P^N})$, with $\eta^{P^N}=-\eta$;
all these forms are equivalent by surjectivity of the field norm.
The purpose of Lang--Shintani descent here is to replace the
semilinear isomorphism problem over $\F_Q$ by an ordinary conjugacy
problem over $\F_P$. For an irreducible self-reciprocal norm, the
descended element is regular elliptic; in particular, the centralizer
order $P^N+1$ is independent of the coefficients of the prescribed
norm polynomial. The extension to other generators is proved in
Section~\ref{sec:generator}.

Choose $W\in\cX_{s,r}(T)$ and an ordered basis $e$ of $W$.
Its iterates form a basis and determine monic block coefficients $q_i$
and the companion $C$. Put $L=\bigoplus_{i=0}^{r-1}T^iW$.
Both $L$ and $T^rL$ are Lagrangian, so the Gram matrix $J$
in the cyclic block basis has the form
\[
 J=\begin{pmatrix}0&U\\-U^{\mathsf T}&0\end{pmatrix}.
\]
Here, for $0\le i,j<r$, the $(i,j)$ block of $U$ is
\[
 U_{ij}=B(T^ie,T^{r+j}e)
       =\tau^i\!\left(B(e,T^{r+j-i}e)\right),
\]
where pairings of ordered lists mean matrices of pairings.
If $i>j$, then $1\le r+j-i<r$, so the last pairing vanishes
by isotropy of $L$. Thus $U$ is block upper triangular.
On the diagonal,
\[
 U_{ii}=\tau^i(R),\qquad R=B(e,T^re).
\]
Nondegeneracy of $J$ makes $U$ invertible, hence its diagonal
blocks, and in particular $R$, are invertible.
Set $\Omega=-J^{-1}$ and
\[
 B_r=\tau^r(R)^{-\mathsf T},\qquad F_i=B_rq_i.
\]
The last column of $\Omega$ is supported only in block $r-1$, and
$\tau(\Omega_{r-1,2r-1})=B_r$.
Consequently the invariance identity gives
\eqref{eq:Omega-recurrence}. Away from row and column $r$, it forces
the triangular Toeplitz pattern \eqref{eq:Omega}; on that row and
column it gives exactly the coefficient symmetry displayed in the
proof of Lemma~\ref{lem:form}. Thus $F$ belongs to \eqref{eq:family}.
It is an atom by Lemma~\ref{lem:atom}.

Conversely, Lemma~\ref{lem:form} constructs the unique form with this
pattern from the coefficients. Uniqueness also follows directly from
\eqref{eq:Omega-recurrence}: row $r-1$ of its upper-right block is
specified by the $F_{r+j}$, and the recurrence determines every other
block. Hence the two constructions are inverse up to symplectic
isomorphism. The centralizer acts freely on frames: an element fixing
$e$ and commuting with $T$ fixes every cyclic block. Each $W$ has
$|\GL_s(Q)|$ frames, proving \eqref{eq:frame}.
Thus the numerator of \eqref{eq:frame} counts ordered bases of
admissible splitting subspaces, while its denominator accounts for
the free action of the semilinear symplectic centralizer on frames.
This is the passage from a geometric subspace count to a count of
coefficient tuples.
\end{proof}

\section{Semilinear traces on the full flag representation}\label{sec:traces}
Write $\Phi(c)=c^P$ and initially take $\tau=\Phi$.
Let $\mathscr B_Q$ be the complete isotropic flag set of a
$2N$-dimensional symplectic space over $\F_Q$.
Writing $G_Q=\Sp_{2N}(\F_Q)$ and letting $B_Q\subset G_Q$ be the
stabilizer of a fixed complete isotropic flag, we have
$\mathscr B_Q\simeq G_Q/B_Q$. Thus
\[
 \Q[\mathscr B_Q]\simeq
 \operatorname{Ind}_{B_Q}^{G_Q}\mathbf 1
\]
is the permutation representation of $G_Q$ on complete isotropic flags.
We reserve $Q=P^H$ for the finite-field size. The independent
Hecke deformation parameter is denoted by $z$: the algebra
$\cH_z(W(C_N))$ specializes to the flag adjacency algebra at
$z=Q$ and to the Weyl group algebra at $z=1$.
For $w\in W(C_N)$, the standard Hecke operator $T_w$ has a
geometric interpretation as the adjacency operator for relative
position $w$ on complete isotropic flags. With the convention
used here, its action on functions is
\[
 (T_w\varphi)(\mathcal F)=
 \sum_{\substack{\mathcal F'\in\mathscr B_Q\\
             \operatorname{relpos}(\mathcal F,\mathcal F')=w}}
       \varphi(\mathcal F').
\]
Consequently, a trace involving $T_w$ and a semilinear flag
permutation records flags whose relative position with their image
is prescribed (up to inversion if the opposite convention is used).
The rational permutation module $\Q[\mathscr B_Q]$ has the double-centralizer decomposition
\begin{equation}\label{eq:decomp}
 \Q[\mathscr B_Q]=\bigoplus_{\lambda=(\alpha,\beta)\vdash N}
 M_\lambda(Q)\otimes E_\lambda(Q).
\end{equation}
Here $E_\lambda(Q)$ is the simple module of the equal-parameter Hecke
algebra $\cH_Q(W(C_N))$, normalized by
$(T_i-Q)(T_i+1)=0$, and $M_\lambda(Q)$ is the corresponding principal
series representation of $\Sp_{2N}(Q)$. We use the convention that
the sign-change generator $s_0$ acts by $Q$ on $E_{((N),\varnothing)}$
and by $-1$ on $E_{(\varnothing,(N))}$.
The Hecke algebra is split over $\Q$ for positive rational $Q$;
this follows, for example, from the seminormal matrix-unit construction
in \cite{Mathas}. In Ariki--Koike notation the parameters
are $(Q_1,Q_2)=(Q,-1)$, with the deformation parameter
specialized to $Q$; their cross factors
$Q^{d+1}+1$ are nonzero for $Q>0$, as are the type-$A$
Poincar\'e factors. This fixes the convention for the Murphy
content eigenvalues used in Section~\ref{sec:hecke}. Field automorphisms commute with all adjacency
operators and act on the rational multiplicity spaces $M_\lambda(Q)$.

For any semilinear symplectic $T=y\Phi$, define
\[
 t_\lambda(H)=\Tr(T\mid M_\lambda(Q)).
\]
Write $\chi_\lambda$ for the irreducible character of $W(C_N)$ labelled by $\lambda$.
An empty row or column below means the empty partition.

\begin{lemma}[Full-flag coefficients at a strongly regular norm]
\label{lem:full-flag-coefficients}
Use the standard generator $\Phi$. Let $T=y\Phi$ and let its
Shintani norm $g$ be strongly regular semisimple (its algebraic centralizer is a maximal torus), of arbitrary signed Weyl torus type $c_g$. Set $S_{\lambda,\rho}=\langle R_\lambda,\rho\rangle$, with
rows indexed by the principal-series Weyl labels and columns by
the unipotent characters of $\Sp_{2N}(P)$. Then
\[
 t_\lambda(H)=\sum_\rho S_{\lambda,\rho}\omega_\rho^H\rho(g).
\]
For even $H$ this is $\chi_\lambda(c_g)$. For odd $H$ it is the
value of the principal-series unipotent character with label
$\lambda$ at $g$, obtained by applying the principal-series
Fourier block to the Weyl values.
\end{lemma}
\begin{proof}
Choose $h$ with $y=h\Phi(h)^{-1}$ and put
$g=\Phi^H(h)^{-1}h$. Then $g$ is $\Phi$-fixed, and replacing $h$ by
$hk$ with $k\in\mathbf G^\Phi$ conjugates $g$ by $k$. This defines the
norm class. The substitution $\mathcal F=h\mathcal E$ identifies the
forward relative-position count at $v$ with the fixed points of
$g^{-1}\Phi^H$ on $X(v)$. Inverse pullback gives group argument $g$.
The compactly supported trace formula applies to this Frobenius twist.
We use Asai's twisted trace comparison \cite[Theorem~1.4.1,
Lemmas~2.4.5--2.4.7 and Theorem~2.4.10]{Asai}, together with the
Digne--Michel expansion \cite[Ch.~III, Corollary~3.5(i)]{DM85}
(as written in \cite[proof of Theorem~1.6]{Geck}). The Hecke basis here
is the adjacency basis, with quadratic relation $(T_i-Q)(T_i+1)=0$;
the extension of each multiplicity representation is the one induced
by the permutation of flags. Comparing the expansions in the independent
specialized Hecke characters identifies the displayed coefficients.
In split symplectic type the phase assertion at every field size is
Asai's Proposition~2.4.4, not the sufficiently-large-field phase rule
of Digne--Michel VII. Consequently $\omega_\rho^2=1$.
In even degree the coefficient is $R_\lambda(g)=\chi_\lambda(c_g)$.
In odd degree it is the same class function as for $H=1$.
For that degree the flag action is the linear action of $y$;
$y=h\Phi(h)^{-1}$ and $g=\Phi(h)^{-1}h$ are geometrically conjugate,
and are rationally conjugate by Lang's theorem for their connected
centralizer. Hence the coefficient is the ordinary principal-series
character value at $g$. The regular-semisimple evaluations for small
fields are also covered by \cite{AsaiSmall}. These comparisons use
the norm convention just specified, without interchanging Shintani
norm conventions in characteristic two.

To evaluate it, let $S_g=C_{\Sp_{2N}}(g)$. By the Deligne--Lusztig character formula \cite{DL,DMbook}, the indicator of
the rational class of $g$ is the uniform class function
\[
 \mathbf 1_{[g]}=
 \frac{1}{|S_g^\Phi|}\sum_{\theta\in\operatorname{Irr}(S_g^\Phi)}
              \overline{\theta(g)}R_{S_g}(\theta).
\]
Indeed, at an arbitrary element the Deligne--Lusztig
character formula is a sum of torus character values on
rational conjugates of its semisimple part, with Green
function factors independent of $\theta$. Character
orthogonality makes the sum over $\theta$ vanish unless one
of those conjugates equals $g$. The centralizer is then a
torus and the unipotent part is trivial. At $g$ exactly the
identity coset of its rational torus normalizer contributes
after summing the characters, and gives $|S_g^\Phi|$.
Consequently orthogonal projection to the uniform space
preserves character values at $g$. For a unipotent
character its projection lies in the span of the orthonormal
$R_\lambda$, by orthogonality of the other rational series.
In particular, $\rho(g)=\sum_\lambda S_{\lambda,\rho}
\chi_\lambda(c_g)$, since the family matrix is real. For a
principal-series column this gives precisely the announced
Fourier evaluation.
\end{proof}

\begin{theorem}[Parity of the full-flag traces]\label{thm:traces}
The traces are independent of the prescribed irreducible norm $G$.
For odd $H$,
\begin{equation}\label{eq:odd-traces}
 t_\lambda(H)=
 \begin{cases}(-1)^j,&\lambda=((N-j),(1^j)),\quad 0\leq j\leq N,\\
 0,&\text{otherwise}.
 \end{cases}
\end{equation}
For even $H$, $t_\lambda(H)=\chi_\lambda(c)$, or explicitly
\begin{equation}\label{eq:even-traces}
 \begin{aligned}
 t_{((N-j,1^j),\varnothing)}(H)&=(-1)^j,\\
 t_{(\varnothing,(N-j,1^j))}(H)&=-(-1)^j
 \qquad(0\leq j<N),
 \end{aligned}
\end{equation}
and all other traces vanish.
\end{theorem}

\begin{proof}
Apply Lemma~\ref{lem:full-flag-coefficients} with $c_g=c$, a negative $N$-cycle. For a negative
$N$-cycle, the wreath-product character rule gives zero
unless one bipartition component is empty. The remaining
symmetric-group character at an $N$-cycle is zero except
on hooks, with value $(-1)^j$ for leg $j$. The coordinate
sign character contributes the additional minus sign on
negative hooks. This proves the even formula.

For odd $H$ use the principal Fourier blocks. For
$1\le j<N$, the positive hook of leg $j$, the negative
hook of leg $j-1$, and $((N-j),(1^j))$ have symbols with
long and short rows
\[
 \binom{\{1,\ldots,j,N\}}{\{0,\ldots,j-1\}},\qquad
 \binom{\{0,\ldots,j\}}{\{1,\ldots,j-1,N\}},\qquad
 \binom{\{0,\ldots,j-1,N\}}{\{1,\ldots,j\}} .
\]
These follow by taking beta numbers with row lengths
$j+1,j$. They have the same doubles and the same three
singles $0,j,N$; the third symbol is interlacing and
hence special. In special, positive, negative order the
principal block of the ordinary double of the group $\mathbb Z/2$ is
$\frac12\left(\begin{smallmatrix}1&1&1\\1&1&-1\\1&-1&1\end{smallmatrix}\right)$
\cite{LusztigReductive} and \cite[(1.4)--(1.5)]{Geck}. The pair of nonspecial principal
slots consists of the nontrivial character at the identity
and the trivial character at the nonidentity element, so
their Fourier pairing is $-1/2$. Thus the Weyl input
$(0,(-1)^j,(-1)^j)$ maps to $((-1)^j,0,0)$.
The two endpoint labels, trivial and determinant, are
singleton families and retain their values. This also
covers $N=1$, when only the endpoints occur. Every other
family has zero input, proving the odd formula.
\end{proof}

\section{The block Hecke identity}\label{sec:hecke}

Throughout this section $z$ is an independent Hecke parameter,
with relations $(T_i-z)(T_i+1)=0$ and cyclotomic parameters
$(z,-1)$. The calculations are subsequently specialized to
$z=Q$. At $z=1$, they become ordinary Weyl group calculations.

The trace theorem leaves only mixed row--column labels for odd
extension degree and single-component hooks for even extension
degree. We compute the block-rotation operator on their
parabolic invariants. A longest-element identity controls the
power of $z$ in each trace, reducing the remaining calculation
to ordinary Weyl group characters at $z=1$.
We use the partial flag of type
$(s,2s,\ldots,rs)$. Use the signed-permutation model of $W(C_N)$,
with $s_0$ changing the sign of coordinate $1$ and the
other simple generators swapping adjacent coordinates. Put
\[
 W_J=S_s^r,\qquad b=\ell(w_J)=r\binom{s}{2},
 \qquad \ell=(r-1)s^2+\frac{s(s+1)}2=a+N,
\]
where $w_J$ is the longest element of $W_J$.
Let $w$ be the signed block rotation with one-line notation
\begin{equation}\label{eq:w}
 w=[s+1,s+2,\ldots,N,-s,-s+1,\ldots,-1].
\end{equation}
Our one-line convention records the images $w(1),\ldots,w(N)$,
with $w(-i)=-w(i)$. Partition the coordinates into the consecutive
blocks $I_j=\{(j-1)s+1,\ldots,js\}$.
The map sends $I_j$ to $I_{j+1}$ in order for $j<r$;
the last block returns to the first with reversed order and
negative signs:
\[
 w((r-1)s+k)=-(s+1-k)\qquad(1\le k\le s).
\]
Thus the block passing through the wrap-around is both reversed
and sign-changed. Geometrically, the successive blocks in the flag
record $W,TW,\ldots,T^{r-1}W$; applying $T$ shifts them to
$TW,T^2W,\ldots,T^rW$. The signed wrap-around in $w$ encodes
the crossing of the Lagrangian boundary. This is a description of
relative position, not an identification of $T^rW$ with the initial
block. For $r=1$ the positive list in
\eqref{eq:w} is empty. The element $w$ normalizes $W_J$ and permutes its simple reflections,
is minimal in its parabolic double coset, and has length $\ell$.
Let
\[
 e_J(z)=\frac{\sum_{v\in W_J}T_v}{\sum_{v\in W_J}z^{\ell(v)}}.
\]
This projects to the subspace $E_\lambda(z)^J$ on which every
parabolic simple generator acts by $z$.

\begin{lemma}[Longest-element identity]\label{lem:longest}
Let $w_0=-I$ be the longest element of $W(C_N)$. Then
\begin{equation}\label{eq:longest}
 w^r w_J=w_0,\qquad r\ell+b=N^2,\qquad T_w^rT_{w_J}=T_{w_0}.
\end{equation}
\end{lemma}
\begin{proof}
After $r$ rotations, every block returns to its original position
with its order reversed and all signs changed. Multiplication by
$w_J$ reverses each block again, giving $-I$.
The signed-permutation length formula gives
$\ell(w)=(r-1)s^2+s(s+1)/2$; equivalently count the crossings
between successive blocks and those in the signed reversal.
Thus
\[
 N^2=\ell(w_0)\leq \ell(w^r)+\ell(w_J)
       \leq r\ell(w)+b=N^2.
\]
Every inequality is an equality, so concatenating $r$ reduced
words for $w$ and one for $w_J$ gives a reduced word for $w_0$,
which proves the Hecke identity.
\end{proof}

For a partition $\alpha$ write
$\ct(\alpha)=\sum_{(i,j)\in\alpha}(j-i)$, and put
\[
 k_\lambda=\frac{N(N-1)}2+|\alpha|+\ct(\alpha)+\ct(\beta)
 \quad\text{for }\lambda=(\alpha,\beta).
\]

\begin{lemma}[Trace specialization]\label{lem:specialization}
For every positive real $z$,
\begin{equation}\label{eq:trace-specialization}
 \Tr(T_w\mid E_\lambda(z)^J)
 =z^{(k_\lambda-b)/r}
                \Tr(w\mid E_\lambda(1)^J).
\end{equation}
The positive real power is intended. In the nonzero trace formulas
of Proposition~\ref{prop:block-traces}, the resulting exponents are integers.
\end{lemma}
\begin{proof}
The central longest element acts on $E_\lambda(z)$ as
\begin{equation}\label{eq:central-scalar}
 T_{w_0}=(-1)^{|\beta|}z^{k_\lambda}I.
\end{equation}
For an explicit derivation, set
\[
 L_i=z^{1-i}T_{i-1}\cdots T_1T_0T_1\cdots T_{i-1}.
\]
If entry $i$ of a standard tableau lies in box $(a,b)$
(row $a$, column $b$), the eigenvalue of $L_i$ is $z^{1+b-a}$
in the first component and $-z^{b-a}$ in the second component.
Their product is independent of the standard
tableau. The length-additive product of the unnormalized Murphy
elements is $T_{w_0}$, so
$T_{w_0}=z^{N(N-1)/2}\prod_iL_i$, proving
\eqref{eq:central-scalar}; see \cite{Mathas} for the seminormal construction.

On $J$-invariants, $T_{w_J}$ acts by $z^b$.
Lemma~\ref{lem:longest} therefore implies
\[
 \left(z^{-(k_\lambda-b)/r}T_w\right)^r
       =(-1)^{|\beta|}I.
\]
We justify specialization algebraically. Introduce an indeterminate
$u$ and put $z=u^r$. Work over $\mathbb C(u)$ in the split
generic module $E_\lambda(u^r)^J$, and set
\[
 S(u)=u^{-(k_\lambda-b)}T_w,\qquad
 \epsilon=(-1)^{|\beta|}.
\]
Then $S(u)^r=\epsilon I$. Since the characteristic is zero,
$X^r-\epsilon$ has distinct roots. For each root $\zeta$, the
spectral projector is the explicit polynomial
\[
 \Pi_\zeta(u)=\frac1r\sum_{m=0}^{r-1}
                   \zeta^{-m}S(u)^m.
\]
It is idempotent, so its trace over $\mathbb C(u)$ equals
its rank, a nonnegative integer independent of $u$.
Consequently
\[
 \Tr(S(u))=\sum_{\zeta^r=\epsilon}
                   \zeta\,\operatorname{rank}_{\mathbb C(u)}\Pi_\zeta(u)
\]
is constant. Hence the generic trace of $T_w$ is
$u^{k_\lambda-b}$ times a constant.

To identify that constant, specialize at $u=1$. The standard
Specht realizations of the split Ariki--Koike modules and
semisimple deformation identify their specialized characters
with the corresponding Weyl group characters; see
\cite[Sections~2--3]{Mathas}. The semisimplicity factors are
nonzero at every positive $z$, including $1$, and the
denominator of $e_J(z)$ is positive there. Thus
$\Tr(T_we_J(z)\mid E_\lambda(z))$ is regular under these
specializations, and its value at $z=1$ is
$\Tr(w\mid E_\lambda(1)^J)$.
The generic identity therefore specializes to every positive
real $z$, taking $u=z^{1/r}>0$, and gives
\eqref{eq:trace-specialization}. No continuity assertion for
choices of eigenvectors or eigenspaces is needed.
\end{proof}

\begin{proposition}[All required block traces]\label{prop:block-traces}
Write $E_\lambda=E_\lambda(z)$ and $e_J=e_J(z)$ in this
proposition. With the empty-partition conventions above, the only
nonzero traces among the following families are
\begin{align}
 \Tr(T_we_J\mid E_{((N-j),(1^j))})
 &=\begin{cases}z^\ell,&j=0,\\(-1)^r z^a,&j=r,\\0,&\text{otherwise},\end{cases}
 \label{eq:mixed-trace}\\
 \Tr(T_we_J\mid E_{((N-j,1^j),\varnothing)})
 &=(-1)^j z^{\ell-sj},&&0\leq j<r,
 \label{eq:positive-hook}\\
 \Tr(T_we_J\mid E_{(\varnothing,(N-j,1^j))})
 &=(-1)^{s+j}z^{\ell-s(j+1)},&&0\leq j<r.
 \label{eq:negative-hook}
\end{align}
The hook traces vanish for $r\leq j<N$.
\end{proposition}
\begin{proof}
It remains only to compute ordinary Weyl group traces.
Let $V_0=\Q^N$ be the signed permutation representation of $W(C_N)$.
Its $j$th exterior power has label $((N-j),(1^j))$.
Under $W_J$, write
\[
 V_0=U\oplus\bigoplus_{i=1}^r V_i,
\]
where $U$ is spanned by the $r$ block sums and each $V_i$ is the
standard representation of its $S_s$. No positive exterior power
of $V_i$ contains the trivial representation. Hence
$(\bigwedge^jV_0)^J=\bigwedge^jU$.
On $U$, $w$ is a negative $r$-cycle, with characteristic polynomial
$X^r+1$. Thus its exterior traces vanish except in degrees $0,r$,
where they are $1,(-1)^r$.

The positive-component hook is the inflation from $S_N$ of the
$j$th exterior power of its standard representation. Its $J$-invariants
are the $j$th exterior power of the $(r-1)$-dimensional space of block
sums modulo the total sum. On this space $w$ acts as the ordinary
$r$-cycle, with characteristic polynomial $(X^r-1)/(X-1)$.
Its exterior traces are $(-1)^j$ for $0\leq j<r$.
The negative-component hook is obtained by tensoring with the
character given by the product of all coordinate signs. Its value
at $w$ is $(-1)^s$, and it is trivial on $W_J$.
This gives the ordinary traces in all three families.

For the mixed family and the positive hook, elementary content sums
give $k_\lambda=N(N-j)$; for the negative hook they give
$k_\lambda=N(N-j-1)$. Consequently
\[
 \frac{k_\lambda-b}{r}=\ell-sj
 \quad\text{or}\quad \ell-s(j+1),
\]
respectively. Apply Lemma~\ref{lem:specialization}; in the mixed
family, the surviving exponent at $j=r$ is $\ell-sr=a$.
\end{proof}

\section{Evaluation of the geometric fiber}\label{sec:evaluation}
We now specialize the independent Hecke parameter of
Section~\ref{sec:hecke} to $z=Q=P^H$.
In this section $e_J$ denotes $e_J(Q)$.
Let $\mathscr P_J$ be the set of $K$-rational partial isotropic flags with dimensions
$s,2s,\ldots,rs$. An admissible $W$ determines the flag
\[
 U_i=W\oplus TW\oplus\cdots\oplus T^{i-1}W\quad(1\leq i\leq r).
\]
The relative position of this flag and its image under $T$ is the
parabolic double coset $W_Jw^{-1}W_J$ for the standard flag associated with our simple system. We show below why the trace can still be written using $w$.

\begin{lemma}\label{lem:partial-flags}
The map $\mathcal U\mapsto U_1$ is a bijection from the partial flags with that relative position onto $\cX_{s,r}(T)$.
Furthermore
\begin{equation}\label{eq:partial-trace}
 \#\cX_{s,r}(T)=
 \sum_\lambda t_\lambda(H)
                     \Tr(T_we_J\mid E_\lambda(Q)).
\end{equation}
\end{lemma}
\begin{proof}
The relative-position conditions are
$U_i+TU_i=U_{i+1}$ for $i<r$ and
$\dim(U_r\cap TU_r)=(r-1)s$.
The first conditions determine every $U_i$ from $W=U_1$ and give
the displayed direct sums. Since $U_r$ is Lagrangian, all pairings
$B(W,T^jW)$ for $0\leq j<r$ vanish.
The pairing between $U_r$ and $TU_r$ has rank $s$, by their stated
intersection dimension. Its only possibly nonzero block is the pairing
between $W$ and $T^rW$, so this block is invertible. The Gram matrix
of $W,TW,\ldots,T^{2r-1}W$ then has invertible triangular cross block.
These $2r$ blocks are independent and span $V$, proving admissibility.
The converse follows from the same pairings.

To identify the double coset, in the standard symplectic
apartment write \(E_j\) for the \(j\)th positive coordinate
block and \(E_j^\vee\) for its paired negative block.
The standard partial flag for the simple system with $s_0$ changing coordinate $1$ has decreasing block order. It and its image under $w^{-1}$ have successive blocks $(E_r,\ldots,E_1)$ and $(E_{r-1},\ldots,E_1,E_r^\vee)$, respectively (internal reversal does not affect a block), and satisfy the
incidence conditions above. Conversely, for a pair satisfying
those conditions the two sequences of successive blocks are
\((W,TW,\ldots,T^{r-1}W)\) and
\((TW,\ldots,T^{r-1}W,T^rW)\).
The nondegenerate pairing between \(W\) and \(T^rW\)
makes their sum a symplectic summand. The intermediate blocks
lie in its orthogonal complement and together form a Lagrangian
there. Choose a basis on each intermediate block and extend their
concatenation to a symplectic basis of the complement. Dual bases
of \(W\) and \(T^rW\) then identify the pair with the standard
pair. This proves that the incidence conditions characterize
\(W_Jw^{-1}W_J\).

The full-flag realization of the partial permutation module is the
image of $e_J$. Since $w^{-1}$ normalizes $W_J$ and is a minimal double-coset
representative, $T_{w^{-1}}$ preserves that image and is exactly its
relative-position adjacency operator. By length additivity,
\[
 T_{w^{-1}}e_J(Q)=\frac{\sum_{v\in W_J}T_{w^{-1}v}}{\sum_{v\in W_J}Q^{\ell(v)}}.
\]
Since $w^{-1}$ normalizes $W_J$, the positions $w^{-1}v$ exhaust the
parabolic double coset. For a fixed first full flag, the numerator
sums over all full refinements of each second partial flag in this
position. A function pulled back from partial flags is constant on
these refinements, whose number is $\sum_{v\in W_J}Q^{\ell(v)}$.
The denominator cancels that multiplicity. With the adjacency convention
of Section~\ref{sec:traces}, let $P_T$ send the basis vector of a flag
$\mathcal F$ to that of $T\mathcal F$. The diagonal entry of the
product of the adjacency matrix with $P_T$ at $\mathcal F$ is the
adjacency entry at $(\mathcal F,T\mathcal F)$. Thus the trace counts
exactly the required positions. Applying \eqref{eq:decomp} gives the sum with $T_{w^{-1}}e_J$.
The longest-element identity also holds for $w^{-1}$: $w$ commutes
with $w_J$, $w_0^2=1$, and the inverse has the same length.
The proof of the trace-specialization lemma thus applies with the
same exponent to $w^{-1}$. On the rational Weyl invariant space the
ordinary traces of $w$ and $w^{-1}$ coincide, because their eigenvalues
are roots of unity and the trace is rational. Specialization at $Q$
therefore gives equal traces for the two standard Hecke basis elements
(not inverse Hecke operators). This proves \eqref{eq:partial-trace}.
\end{proof}

\begin{theorem}[Symplectic block-splitting count]\label{thm:geometric}
For every irreducible semilinear symplectic $T$ as above,
\begin{equation}\label{eq:geometric}
 {\displaystyle
 \#\cX_{s,r}(T)=Q^{(2r-1)\binom{s}{2}}\Psi_{s,r}(Q,H).}
\end{equation}
In particular the answer is independent of $G$.
\end{theorem}
\begin{proof}
For odd $H$, Theorem~\ref{thm:traces} and
\eqref{eq:mixed-trace} leave only two terms:
\[
 \#\cX_{s,r}(T)=Q^\ell+(-1)^r(-1)^rQ^a
              =Q^a(Q^N+1).
\]
For even $H$, equations \eqref{eq:even-traces},
\eqref{eq:positive-hook}, and \eqref{eq:negative-hook} give
\begin{align*}
 \#\cX_{s,r}(T)
 &=\sum_{j=0}^{r-1}
       \left(Q^{\ell-sj}-(-1)^sQ^{\ell-s(j+1)}\right)\\
 &=Q^a(Q^s-(-1)^s)\sum_{j=0}^{r-1}Q^{sj}\\
 &=Q^a\frac{(Q^N-1)(Q^s-(-1)^s)}{Q^s-1}.
\end{align*}
These are the two cases of \eqref{eq:geometric}.
\end{proof}

\section{Generators and completion of the total count}\label{sec:generator}
\begin{lemma}[Coprime powers]\label{lem:powers}
Let $u\in\Sp_{2N}(Q)\rtimes\langle\Phi\rangle$, and let $k$ be
coprime to its order. Every full-flag and partial-flag relative-position
count is the same for $u$ and $u^k$.
\end{lemma}
\begin{proof}
In \eqref{eq:decomp}, all multiplicity representations are defined
over $\Q$. The eigenvalues of $u$ are roots of unity. The cyclotomic
automorphism $\zeta\mapsto\zeta^k$ preserves their rational sum, so
$\Tr(u^k\mid M_\lambda)=\Tr(u\mid M_\lambda)$.
Pair these equalities with the full-flag Hecke operators, or with
$e_J\cH_Qe_J$ for partial flags. The trace identities count the stated
relative positions.
\end{proof}

Now let $\tau=\Phi^b$, $\gcd(b,H)=1$, and $T=C\Phi^b$ have norm
polynomial $G$. If $e$ is the multiplicative order of a root of $G$,
then $T$ has order $He$ in the semidirect product. Choose $k$ with
\[
 kb\equiv1\pmod H,\qquad \gcd(k,He)=1;
\]
the Chinese remainder theorem gives such a $k$. The operator $T^k$
has standard semilinear part $\Phi$, and its norm roots are the
$k$th powers of the roots of $G$, still of degree $2N$.
It generates the same cyclic subgroup as $T$ and has the same
symplectic centralizer. Moreover, raising to $k$ and to its inverse
modulo $He$ gives inverse equivariant bijections between the prescribed
norm conjugacy classes in the two cosets. The standard-generator
class statement therefore holds for $\tau$ as well.
Lemma~\ref{lem:powers} proves the geometric count for this generator.
The algebraic frame correspondence used only semilinearity and is
unchanged. This completes the generator assertion in
Proposition~\ref{prop:frame} and Theorem~\ref{thm:main}.

\begin{proof}[Proof of Theorem~\ref{thm:main}]
The fiber formula \eqref{eq:fiber} follows from
Proposition~\ref{prop:frame} and Theorem~\ref{thm:geometric}.
By Lemma~\ref{lem:atom}, summing over
irreducible self-reciprocal $G$ gives the total.
For completeness, their roots are exactly the elements of degree
$2N$ over $\F_P$ in the cyclic group
\[
 U_N=\{\alpha\in\F_{P^{2N}}^\times:\alpha^{P^N+1}=1\}.
\]
Exclude the $\delta_P=\gcd(2,P-1)$ self-inverse elements
(two for odd $P$, one for even $P$). Every remaining element has degree $2j$ with $j\mid N$
and $N/j$ odd: inversion is the nontrivial involution in its Frobenius
orbit, so $N\equiv j\pmod{2j}$. Conversely every root of an irreducible
self-reciprocal polynomial of degree $2j$ belongs to $U_N$ for such $j$.
Hence
\[
 P^N-\epsilon_P=\sum_{\substack{j\mid N\\N/j\text{ odd}}}2jS_P(2j).
\]
M\"obius inversion gives the multiplier in \eqref{eq:total}.
\end{proof}

\section{Proof in the original skew variable}\label{sec:original-proof}
Keep the parameters of Theorem~\ref{thm:original}, and let $G$ be the
norm polynomial over the $t$-ring. The central variables satisfy
\[
 Z=t^H=(x^h)^m=Y^m.
\]
Coefficient conjugation of $G$ by $c\mapsto c^{p^i}$ is denoted by
$G^{\sigma^i}$.

\begin{lemma}[Norm after substitution]\label{lem:original-norm}
The monic norm of \eqref{eq:original-family} in the $x$-ring is
\begin{equation}\label{eq:original-norm}
 \widehat G_x(Y)=\prod_{i=0}^{d-1}G^{\sigma^i}(Y^m).
\end{equation}
If the original matrix is an atom, $G$ is irreducible.
For an irreducible $G$ and a root $\alpha$, original atomicity is
equivalent to
\begin{equation}\label{eq:root-tests}
 [\F_p(\alpha):\F_p]=2Nd,
 \qquad X^m-\alpha\text{ irreducible over }\F_{p^{2Nd}}.
\end{equation}
\end{lemma}
\begin{proof}
Use Laurent rings, which leave simplicity unchanged because the
constant matrix coefficient is invertible. The $x$-ring is free of
rank $n$ as a right module over the $t$-ring, with basis
$1,x,\ldots,x^{n-1}$. The induced presentation module is the sum of
these $n$ twisted copies of $M_F$, of total $K$-dimension $2Nn$.
Multiplication by $Y=x^h$ permutes them by addition of $h$ modulo $n$,
with $d$ cycles of length $m$. The return operator on the copy indexed
by $i$ has characteristic polynomial $G^{\sigma^i}$. The coefficient twist has this positive
exponent because $x^i\otimes cv=\sigma^i(c)x^i\otimes v$.
The resulting norm has degree $2Ndm=2Nn$, agreeing with the
dimension of the induced presentation module.
For a cyclic block operator, the characteristic polynomial is that
of the return map evaluated at $Y^m$. Taking cycle representatives
$i=0,\ldots,d-1$ proves \eqref{eq:original-norm}.

Induction is faithfully flat, so a proper nonzero submodule in the
$t$-module remains proper and nonzero in the induced module. Thus
original simplicity implies simplicity over the $t$-ring.
For irreducible $G$, put $g_0(Y)=\prod_{i=0}^{d-1}G^{\sigma^i}(Y)$.
It has degree $2Nd$ and is irreducible over $\F_p$ exactly when
$\alpha$ has that degree; in that case it is its minimal polynomial.
If $g_0$ is reducible, so is $g_0(Y^m)$.
Otherwise, for $\beta^m=\alpha$, the field tower gives
\[
 [\F_p(\beta):\F_p]
 =2Nd\,[\F_{p^{2Nd}}(\beta):\F_{p^{2Nd}}].
\]
Thus $g_0(Y^m)$ is irreducible exactly under the second condition in
\eqref{eq:root-tests}. Apply Lemma~\ref{lem:atom} in the $x$-ring.
\end{proof}

\begin{lemma}[Evaluation of the arithmetic multiplier]\label{lem:arithmetic}
The number of irreducible self-reciprocal $G\in\F_{p^d}[Z]$ of degree
$2N$ satisfying \eqref{eq:root-tests} is $B_{N,d,m}(p)$.
\end{lemma}
\begin{proof}
Put $k=Nd$. The relevant roots lie in the cyclic group
$U_k=\{\alpha:\alpha^{p^k+1}=1\}$.
If $m$ is even and $p$ is odd, every $\alpha\in U_k$ is a
square in $\F_{p^{2k}}$, because $p^k+1\mid(p^{2k}-1)/2$,
so the binomial is reducible. If $p$ is even, perfection of the
finite field instead gives
$X^m-\alpha=(X^{m/2}-\beta)^2$ for $\beta^2=\alpha$;
again it is reducible.
For odd $m>1$, the finite-field binomial criterion
\cite[Theorem~3.75]{LN} is equivalent to
\begin{equation}\label{eq:valuations}
 v_\ell(\operatorname{ord}(\alpha))=v_\ell(p^k+1)>0
 \quad\text{for every prime }\ell\mid m.
\end{equation}
Indeed the order divides $p^k+1$, and an odd prime dividing $p^k+1$
does not divide $p^k-1$. In particular $\rad(m)\mid p^k+1$ is necessary.

Every non-self-inverse element of $U_k$ has degree $2j$ with $j\mid k$
and $k/j$ odd. On these elements the exact-degree-$2k$ indicator is
\[
 \sum_{\substack{e\mid k\\e\text{ odd}}}
       \mu(e)\mathbf1_{\alpha\in U_{k/e}}.
\]
For $m=1$, summing the indicator excludes the $\delta_p$ self-inverse elements
and gives
\[
 \sum_{\substack{e\mid k\\e\text{ odd}}}\mu(e)(p^{k/e}-\epsilon_p).
\]
For $m>1$, condition \eqref{eq:valuations} already excludes those elements.
The subgroup $U_{k/e}$ contains eligible elements exactly when
\[
 v_\ell(p^{k/e}+1)=v_\ell(p^k+1)>0\quad(\ell\mid m).
\]
For odd $e$ and $\ell$, lifting the exponent gives
$v_\ell(p^k+1)=v_\ell(p^{k/e}+1)+v_\ell(e)$ whenever
$\ell\mid p^{k/e}+1$. The subgroup condition is therefore precisely
$\gcd(e,m)=1$ and $\rad(m)\mid p^{k/e}+1$.
When it holds, the number of eligible elements in that subgroup is
\[
 (p^{k/e}+1)\prod_{\ell\mid m}(1-\ell^{-1})
 =(p^{k/e}+1)\frac{\varphi(m)}m.
\]
M\"obius inversion gives the numerator in \eqref{eq:arithmetic}.
Each selected $G$ has $2N$ roots, since every selected root has degree
$2N$ over $\F_{p^d}$. Dividing by $2N$, rather than by $2Nd$, proves
the formula.
\end{proof}

\begin{proof}[Proof of Theorem~\ref{thm:original}]
Lemma~\ref{lem:original-norm} selects exactly the norm fibers counted
by Lemma~\ref{lem:arithmetic}. Each has the common size in
Theorem~\ref{thm:main}, which applies to $\tau=\sigma^n=\Phi^m$
since $\gcd(m,H)=1$. Their product is \eqref{eq:original-total}.
When $n\mid h$, $d=n$, $m=1$, and
\[
 B_{N,n,1}(p)=\frac1{2N}
 \sum_{\substack{e\mid Nn\\e\text{ odd}}}\mu(e)(p^{Nn/e}-\epsilon_p)
 =nS_p(2Nn).
\]
\end{proof}

\section{Specializations and consequences}\label{sec:specializations}
\subsection{The scalar specialization and its direct proof}
For $s=1$, Theorem~\ref{thm:main} becomes the scalar formula
\[
 \cD_{1,r}(P,H)=
 \frac{(Q+(-1)^H)(Q^r-(-1)^H)}{P^r+1}.
\]

For $s=1$, write $\cN_r(P,H)$ for the total number of scalar atoms.
Theorem~\ref{thm:main} gives
\begin{equation}\label{eq:scalar-total}
 \cN_r(P,H)=S_P(2r)\cD_{1,r}(P,H)
 =\frac{S_P(2r)}{P^r+1}(Q+(-1)^H)(Q^r-(-1)^H).
\end{equation}
Appendix~\ref{app:scalar} proves the scalar fiber formula directly
from the Coxeter cyclic-line model. This proof uses neither the
full-flag parity theorem nor the block Hecke identity.
The extension to arbitrary generators is the common argument in
Section~\ref{sec:generator}; original-variable atomicity is governed
by Section~\ref{sec:original-proof} with $N=r$.

\subsection{Quadratic matrices and other specializations}
For $r=1$, it becomes the quadratic matrix formula
\[
 \cD_{s,1}(P,H)=
 \frac{|\GL_s(Q)|Q^{\binom{s}{2}}}{P^s+1}
 \left(Q^s+(-1)^{(s-1)(H-1)}\right).
\]
Thus the same theorem contains both extensions.
For $H=1$, the fiber simplifies to
\[
 \cD_{s,r}(P,1)=|\GL_s(P)|P^{(2r-1)\binom{s}{2}}.
\]
If $s$ is even, the two parity cases in the geometric count combine as
\[
 \#\cX_{s,r}(T)=Q^a\bigl(Q^{rs}-(-1)^H\bigr).
\]
For example, the quartic matrix family of size two has fiber
\[
 \cD_{2,2}(P,H)=\frac{|\GL_2(Q)|Q^3}{P^4+1}
                         \bigl(Q^4-(-1)^H\bigr).
\]
At $P=3,H=1$ this is $1296$ per irreducible norm, and there are
$S_3(8)=10$ such norms, giving $12960$ atoms.
At $P=2,H=1$ the same formula gives $48$ per norm and
$S_2(8)=2$ norms, hence $96$ atoms. For comparison, the quadratic
matrix family with $P=2$, $s=2$ has fiber sizes $12$ at $H=1$
and $2160$ at $H=2$. These small cases also check that the
symmetric central coefficient is not being replaced by an
alternating coefficient in characteristic two.

The formulas are sums over all invertible outer coefficients.
A prescribed value of $B_r$ imposes a specified mixed Gram matrix on
the frames and is a different counting problem. The statements here, including the original-variable theorem,
hold in characteristic two as well. Fixing the outer coefficient
is a separate problem in every characteristic.

\subsection{Scalar consequences}\label{scalar:sec:consequences}

\begin{corollary}[The quartic family]\label{scalar:cor:quartic}
The number of atoms
\[
 bt^4+ct^3+at^2+\tau^{-1}(c)t+\tau^{-2}(b),
 \qquad a,c\in\F_Q,\ b\in\F_Q^\times,
\]
is
\[
 \cN_2(P,H)=\frac{(P^2-\epsilon_P)(Q-1)}{4(P^2+1)}
 \begin{cases}Q^2+1,&H\text{ odd},\\(Q+1)^2,&H\text{ even}.
 \end{cases}
\]
\end{corollary}
\begin{proof}
Use $S_P(4)=(P^2-\epsilon_P)/4$ in \eqref{eq:scalar-total}.
\end{proof}

\subsection{Consequences for earlier scalar conjectures}
In this subsection specialize $P=p$ and $H=h$, retaining
$Q=p^h$ for the field size (denoted by $q$ in the cited preprint), with
$p$ an odd prime power. Let $N_{2r}$ denote the number of
self-adjoint irreducible Laurent polynomials of degree $2r$
in the sense of \cite[Section~7]{TsushimaZenodo}, where degree
means the difference between the extremal exponents.
Self-adjointness forces those exponents to be $-r,r$, so
multiplication on the right by the unit $t^r$ identifies this
count with $\cN_r(p,h)$ in \eqref{eq:scalar-total}.
The earlier notation $S_{2r}$ counts all self-reciprocal
irreducible polynomials, whereas $S_p(2r)$ here counts the monic
ones. To distinguish them, put
\[
 S^{\mathrm{all}}_{2r}=(p-1)S_p(2r).
\]

\begin{corollary}[Earlier conjectures in odd characteristic]
\label{cor:zenodo-conjectures}
The scalar specialization has the following consequences.
\begin{enumerate}[label=\textup{(\roman*)}]
\item If $h$ is odd, then
\begin{equation}\label{eq:zenodo-quartic}
 N_4=\frac{(p-1)(p^2-1)}4\,
       \frac{p+1}{Q+1}\,\frac{Q^4-1}{p^4-1}.
\end{equation}
This proves the odd-extension case of the formula attributed to
\cite[Conjecture~7.3]{TsushimaZenodo}.
\item If $h$ is odd and $\gcd(h,r)=1$, then
\begin{equation}\label{eq:zenodo-divisibility}
 N_{2r}\ \text{divides}\
 S^{\mathrm{all}}_{2r}\frac{Q^{2r}-1}{p^{2r}-1}.
\end{equation}
Thus \cite[Conjecture~7.1]{TsushimaZenodo} holds in this range.
\end{enumerate}
\end{corollary}
\begin{proof}
For odd $h$, the scalar formula reads
\[
 N_{2r}=\frac{S_p(2r)}{p^r+1}(Q-1)(Q^r+1).
\]
Taking $r=2$, using $S_p(4)=(p^2-1)/4$, and factoring
$Q^4-1=(Q-1)(Q+1)(Q^2+1)$ proves
\eqref{eq:zenodo-quartic}. In the notation of the earlier
preprint its parameter $\gcd(p-1,p+1)$ is $2$ here.

For the second assertion, divide the proposed multiple by
$N_{2r}$. The quotient is
\[
 \frac{S^{\mathrm{all}}_{2r}(Q^{2r}-1)}
      {(p^{2r}-1)N_{2r}}
 =\frac{(p-1)(Q^r-1)}{(p^r-1)(Q-1)}
 =\left.
 \frac{(X^{hr}-1)(X-1)}{(X^h-1)(X^r-1)}
 \right|_{X=p}.
\]
When $\gcd(h,r)=1$, the rational function on the right lies
in $\mathbb Z[X]$. Indeed, in its cyclotomic factorization
the only common divisor index of $h$ and $r$ is $1$, whose
factor is restored by $X-1$; every exponent is nonnegative.
The evaluated quotient is therefore a positive integer,
proving \eqref{eq:zenodo-divisibility}.
\end{proof}

\begin{remark}[Even extension degree in the earlier divisibility conjecture]
\label{rmk:zenodo-even-counterexample}
The parity-free divisibility assertion attributed to Conjecture~7.1 of \cite{TsushimaZenodo}, with the normalization above and $\gcd(h,r)=1$, is false. The exact hypotheses and normalization of the cited preprint should be checked against its original statement before interpreting this as a counterexample to that conjecture.
For example, take $p=3$, $h=2$, and $r=3$ (degree $6$).
Then $S_3(6)=4$ and the even-$h$ formula gives
\[
 N_6=\frac4{3^3+1}(9+1)(9^3-1)=1040,
 \qquad
 S^{\mathrm{all}}_6\frac{9^6-1}{3^6-1}=5840.
\]
Although $\gcd(2,3)=1$, $1040$ does not divide $5840$.
Thus the quartic formula holds in odd characteristic for odd extension degree,
whereas the general divisibility conjecture requires a
restriction such as the odd-extension hypothesis above.
\end{remark}

\subsection{Scalar recurrences and generating functions}
\begin{corollary}[A four-term exponential formula]\label{scalar:cor:recurrence}
Put $c_r(P)=S_P(2r)/(P^r+1)$. Then
\begin{equation}\label{scalar:eq:four-terms}
 \cN_r(P,H)=c_r(P)
 \left((P^{r+1})^H+(-P^r)^H-(-P)^H-1\right).
\end{equation}
For fixed $P$ and $r\geq2$, the sequence in $H\geq1$ has minimal
homogeneous constant-coefficient recurrence order four over $\mathbb Q$,
with characteristic polynomial
\begin{equation}\label{scalar:eq:recurrence-polynomial}
 (X-P^{r+1})(X+P^r)(X+P)(X-1).
\end{equation}
For $r=1$ the order is two, with characteristic polynomial
$(X-P^2)(X-1)$.
\end{corollary}
\begin{proof}
Expand the product in \eqref{eq:scalar-total}. For $r\geq2$ the four
bases in \eqref{scalar:eq:four-terms} are distinct and their coefficients
are nonzero. Indeed a generator of the norm-one group of order $P^r+1$
has degree $2r$, so
$S_P(2r)>0$. Linear independence of exponential sequences, or the
Vandermonde determinant, shows that every recurrence polynomial
must vanish at all four bases. Their product gives a recurrence.
For $r=1$ the middle two terms cancel and the same argument applies.
\end{proof}

The ordinary generating function is consequently
\begin{equation}\label{scalar:eq:generating}
 \sum_{H\geq1}\cN_r(P,H)u^H
 =c_r(P)\left(
 \frac{P^{r+1}u}{1-P^{r+1}u}
 -\frac{P^ru}{1+P^ru}
 +\frac{Pu}{1+Pu}
 -\frac{u}{1-u}\right).
\end{equation}

There is also a form with no denominator depending on $P$ apart
from the constant $2r$:
\begin{equation}\label{scalar:eq:polynomial-form}
 \cN_r(P,H)=\frac{P^H+(-1)^H}{2r}
 \left(\sum_{\substack{d\mid r\\d\ \mathrm{odd}}}
 \mu(d)(P^{r/d}-\epsilon_P)\right)
 \left(\sum_{j=0}^{H-1}(-1)^jP^{r(H-1-j)}\right).
\end{equation}
This follows by dividing $P^{rH}-(-1)^H$ by $P^r+1$.
In particular, for fixed $r,H$ the count is a polynomial in $P$
with rational coefficients on each of the two characteristic classes
($P$ odd or $P$ even). Formula~\eqref{eq:scalar-total} is shorter,
whereas \eqref{scalar:eq:polynomial-form} makes this polynomiality explicit.

For $H=1$, \eqref{eq:scalar-total} reduces to
\[
 \cN_r(P,1)=(P-1)S_P(2r),
\]
as expected from ordinary self-reciprocal polynomials. If $r$ is a
power of two, the coefficient is simply
\[
 c_r(P)=\frac{P^r-\epsilon_P}{2r(P^r+1)}.
\]
For $r=2^u3^e$ with $e\geq1$, putting $x=P^{r/3}$ gives the further
cancellation
\[
 c_r(P)=\frac{x^3-x}{2r(x^3+1)}
       =\frac{x(x-1)}{2r(x^2-x+1)}.
\]
These identities simplify the degree-dependent coefficient without
changing the four-term dependence on $H$.

\subsection{Scalar examples in the original variable}
Let $\mathcal M_{r,n}(p,h)$ denote the total from
Theorem~\ref{thm:original} when $s=1$, with $r$ still the
scalar half-degree before substitution.

For $r=1$ and $n\mid h$, the answer simplifies to
\[
 \mathcal M_{1,n}(p,h)=nS_p(2n)\frac{p^{2h}-1}{p^n+1}.
\]
For instance, $\mathcal M_{1,2}(3,2)=32$ and
$\mathcal M_{1,2}(3,4)=2624$. For $p=5$, $n=3$, and $h=1$ or $2$,
one has $d=1$, $m=3$, $B_{1,1,3}(5)=2$, giving respectively
$\mathcal M_{1,3}(5,1)=8$ and $\mathcal M_{1,3}(5,2)=208$.
These examples illustrate both constant-field descent and a
nontrivial odd power substitution.

\subsection{Squarefree norm fibers}\label{sec:squarefree}
Let $G$ now be monic, squarefree and self-reciprocal of degree
$2N$, with no roots at $1$ or $-1$. These exclusions hold for a
squarefree characteristic polynomial of a symplectic isometry:
the $1$- and $-1$-eigenspaces, when present, are nondegenerate
alternating spaces and have even dimension. In characteristic two
there is just one eigenvalue to exclude. Write
$(\ell_\nu,\varepsilon_\nu)_\nu$ for the signed cycle type:
a reciprocal pair of degree-$\ell_\nu$ irreducibles gives a
positive cycle, and a self-reciprocal irreducible of degree
$2\ell_\nu$ gives a negative cycle. Let
\[
 Z_P(c)=\prod_\nu(P^{\ell_\nu}-\varepsilon_\nu),
 \qquad \varepsilon=\prod_\nu\varepsilon_\nu .
\]

\begin{theorem}[Scalar squarefree fibers]\label{thm:squarefree-scalar}
For $s=1$, the number of coefficient tuples with normalized norm
$G$ is
\[
 \frac{Q-1}{Z_P(c)}
 \begin{cases}
 \displaystyle\prod_\nu(Q^{\ell_\nu}-\varepsilon_\nu),
       &H\text{ odd},\\[2mm]
 \displaystyle\frac{Q-\varepsilon}{Q-1}
       \prod_\nu(Q^{\ell_\nu}-1),&H\text{ even}.
 \end{cases}
\]
This holds for every generator $\tau$. In particular, at $H=1$
every such norm fiber has size $P-1$.
\end{theorem}

\begin{proposition}[Squarefree fibers in arbitrary matrix size]
\label{prop:squarefree-matrix}
Let $T$ have Shintani norm $g$ with characteristic polynomial $G$.
For the standard generator, put
\[
 \Gamma_{\lambda,H}(g)=
   \sum_{\rho}\langle R_\lambda,\rho\rangle
                 \omega_\rho^H\rho(g),
\]
where $R_\lambda$ is the principal-series almost character and
$\omega_\rho$ is the Frobenius phase of the unipotent character
$\rho$. Then the fiber cardinality is
\[
 \frac{|\GL_s(Q)|}{Z_P(c)}
 \sum_\lambda \Gamma_{\lambda,H}(g)
                    \Tr(T_we_J\mid E_\lambda(Q)).
\]
The formula reduces the fiber computation to Hecke and Fourier traces determined by the signed cycle type:
the coefficients are Weyl values at even $H$ and are determined
by the principal blocks of the family Fourier matrices at odd $H$.
\end{proposition}
\begin{proof}
For the standard generator use Lang--Shintani descent.
A squarefree symplectic characteristic polynomial as above gives
one rational class with torus centralizer of order $Z_P(c)$.
Indeed each reciprocal pair gives dual eigenspaces over a field
of cardinality $P^{\ell_\nu}$, whose compatible pairing is unique
up to isometry and whose centralizer is its multiplicative group.
Each self-reciprocal factor gives a trace form twisted by the
nontrivial involution of the quadratic extension. Surjectivity
of the field norm gives uniqueness, and its centralizer is the
norm-one subgroup. Distinct factors give orthogonal summands
except for mutual reciprocal partners.

The frame construction and its inverse in
Proposition~\ref{prop:frame} use the cyclic block basis and its
alternating form, so apply also to the squarefree fibers. The
centralizer acts freely for the same reason: fixing the first
ordered block fixes every iterate. The resulting ratio is
$|\GL_s(Q)|/Z_P(c)$ times $\#\cX_{s,r}(T)$.
The geometric bijection of Lemma~\ref{lem:partial-flags} uses
only the relative position, and thus also applies here. The strongly regular trace identity of
Lemma~\ref{lem:full-flag-coefficients} supplies the full-flag
coefficients, including their parity and signed torus
dependence. Applying the parabolic adjacency normalization
of Lemma~\ref{lem:partial-flags} proves the displayed formula.
\end{proof}

\begin{proof}[Proof of Theorem~\ref{thm:squarefree-scalar}]
For $s=1$ the block rotation is a Coxeter element and $e_J=1$.
The only Hecke traces that can contribute are the pure hooks.
For the positive and negative hooks of leg $j$, respectively,
write their Weyl character labels as $\chi_j^+$ and $\chi_j^-$.
Their Hecke traces are $(-1)^jQ^{r-j}$ and
$(-1)^{j+1}Q^{r-1-j}$ for $0\le j<r$,
by \eqref{eq:positive-hook}--\eqref{eq:negative-hook} and
\cite[Proposition~2.3(ii)]{Geck}. In rank one these are $Q$
and $-1$ directly.

At even $H$, write $\pi$ for the unsigned permutation of the
cycles of $c$. The positive hook values are the exterior-power
traces of the standard reflection representation of $\pi$,
and $\chi_j^-(c)=\varepsilon\chi_j^+(c)$. Summing gives
\[
 (Q-\varepsilon)\det(QI-\pi\mid \mathrm{Std})
 =\frac{Q-\varepsilon}{Q-1}\prod_\nu(Q^{\ell_\nu}-1).
\]
Here $\mathrm{Std}$ is the quotient of the permutation
representation by its trivial line, including the zero-space
case when $r=1$.

At odd $H$, pair the positive hook of leg $j$ with the negative
hook of leg $j-1$, for $1\le j<r$. Both Hecke traces are
$(-1)^jQ^{r-j}$. The family containing these two hooks has
three single entries $0,j,r$ and doubles $1,\ldots,j-1$ in
its symbol. To see this, with long and short row lengths
$j+1,j$, the three principal symbols are
\[
 \binom{\{1,\ldots,j,r\}}{\{0,\ldots,j-1\}},\qquad
 \binom{\{0,\ldots,j\}}{\{1,\ldots,j-1,r\}},\qquad
 \binom{\{0,\ldots,j-1,r\}}{\{1,\ldots,j\}}.
\]
The third is the interlacing (special) symbol, for the mixed
bipartition $((r-j),(1^j))$. In the order special, positive,
negative, the principal block of the family group of order two Fourier
matrix is
$\tfrac12\left(\begin{smallmatrix}1&1&1\\1&1&-1\\1&-1&1\end{smallmatrix}\right)$
\cite{LusztigReductive,Geck}. The sum of the two pure hook
coefficients is therefore the Weyl value of the mixed
bipartition. The unpaired trivial and determinant characters
are singletons. If $V_{\rm refl}$ is the signed reflection
representation, the mixed labels index $\bigwedge^j V_{\rm refl}$,
with the two singleton endpoints at $j=0,r$.
Thus the odd-degree sum is
\[
 \det(QI-c\mid V_{\rm refl})
       =\prod_\nu(Q^{\ell_\nu}-\varepsilon_\nu).
\]
The frame ratio gives the stated scalar formulas. At $H=1$
the odd numerator product equals $Z_P(c)$.

For another generator $\tau=\Phi^b$, use the coprime-power argument
of Lemma~\ref{lem:powers}, with the exponent chosen coprime to
the order of the semilinear map. Raising the norm eigenvalues
to this power is injective on the roots of unity in question
and commutes with Frobenius and inversion. It therefore
preserves squarefreeness and the signed cycle type.
The centralizer is preserved, as is the relative-position count.
The frame ratio applies to the original generator by the same
semilinear block construction.
\end{proof}

A reducible $G$ in this subsection gives a fiber of nonatoms
by Lemma~\ref{lem:atom}. For the negative single cycle both
products reduce to the scalar cases of \eqref{eq:fiber}.

\appendix
\section{A direct scalar proof through the Coxeter variety}\label{app:scalar}
This appendix gives a direct proof of the scalar specialization
of Theorem~\ref{thm:main}. It retains the cyclic-vector geometry
that the general block calculation subsumes. The proof uses the common irreducible-norm criterion, Lang--Shintani class correspondence, the uniform projection argument of Lemma~\ref{lem:full-flag-coefficients}, and the generator reduction; the proof
does not use Theorem~\ref{thm:traces}, the block Hecke calculation,
or Theorem~\ref{thm:geometric}.

Here $s=1$, $P$ is any prime power, $Q=P^H$, and initially $\tau(c)=c^P$.
We write $R=K[t;\tau]$ and consider
\begin{equation}\label{appscalar:eq:family}
 F_{a,\boldsymbol b}(t)
 =at^r+\sum_{j=1}^r
 \bigl(b_jt^{r+j}+\tau^{-j}(b_j)t^{r-j}\bigr),
 \qquad a,b_1,\ldots,b_{r-1}\in K,\quad b_r\in K^\times.
\end{equation}
For $\widehat F=b_r^{-1}F_{a,\boldsymbol b}$, the monic companion
operator $T$ has norm characteristic polynomial $G_F$ as in
\eqref{eq:norm}. In this appendix $B$ denotes the alternating
form, while $b_j$ denote scalar polynomial coefficients.

\begin{theorem}[Scalar norm fibers]\label{appscalar:thm:fibers}
For every monic irreducible self-reciprocal $G\in\F_P[Z]$
of degree $2r$, the number of tuples in
\eqref{appscalar:eq:family} with $G_F=G$ is
\[
 \frac{(Q+(-1)^H)(Q^r-(-1)^H)}{P^r+1}.
\]
Consequently their total is \eqref{eq:scalar-total}.
\end{theorem}

\subsection{Self-adjoint coefficients and symplectic cyclic vectors}
\label{appscalar:sec:cyclic}

A $\tau$-semilinear map $T$ on a $K$-vector space satisfies
$T(xv)=\tau(x)T(v)$. It is called irreducible if it has no nonzero
proper $T$-stable $K$-subspace. A semilinear symplectic space is a
triple $(V,T,B)$, where $B$ is a nondegenerate alternating $K$-bilinear
form and
\begin{equation}\label{appscalar:eq:invariance}
 B(Tx,Ty)=\tau(B(x,y)).
\end{equation}

We first record a companion-duality calculation. On $V^*=\Hom_K(V,K)$,
the dual semilinear operator is
\[
 (T^*\lambda)(x)=\tau\bigl(\lambda(T^{-1}x)\bigr).
\]

\begin{lemma}[Dual companion polynomial]\label{appscalar:lem:dual}
Suppose $v,Tv,\ldots,T^{m-1}v$ is a basis, $T$ is invertible, and
$\widehat F(T)v=0$, where $\widehat F(t)=\sum_{i=0}^m \widehat F_it^i$, $\widehat F_m=1$ and $\widehat F_0\ne0$.
Let $\lambda$ be the functional extracting the coefficient of $T^{m-1}v$.
Then $\lambda$ is cyclic for $T^*$ and its monic annihilator is
\begin{equation}\label{appscalar:eq:dualpoly}
 \widehat F^\vee(t)=\frac{1}{\tau^{m-1}(\widehat F_0)}
 \sum_{i=0}^m\tau^{i-1}(\widehat F_{m-i})t^i.
\end{equation}
If a cyclic vector with monic annihilator $\widehat F$ is multiplied by
$s\in K^\times$, the new monic annihilator has coefficient
$\widehat F_i\tau^m(s)/\tau^i(s)$ at $t^i$.
\end{lemma}
\begin{proof}
Let $C_{\widehat F}$ be the companion matrix of $\widehat F$. In the displayed cyclic basis, $T=C_{\widehat F}\tau$ and
$T^*=C_{\widehat F}^{-\mathsf T}\tau$ in the dual basis. The inverse-transpose companion
matrix sends the last dual basis vector to $-\widehat F_0^{-1}$ times the
first. Its successive semilinear iterates are triangular in the
remaining dual basis vectors, with nonzero diagonal entries.
Thus $\lambda$ is cyclic. Substitution of $C_{\widehat F}^{-\mathsf T}\tau$
gives the relation \eqref{appscalar:eq:dualpoly}; equivalently its numerator is
$t^{m-1}\widehat F^\dagger t$, written with coefficients on the left.
The final assertion follows by substituting
$T^i(sv)=\tau^i(s)T^iv$ into the cyclic relation.
\end{proof}

\begin{proposition}[Cyclic-vector correspondence]\label{appscalar:prop:cyclic}
There is a bijection between the atoms in \eqref{appscalar:eq:family} and the
isomorphism classes of quadruples $(V,T,B,v)$ with
\begin{enumerate}[label=(\roman*),nosep]
 \item $\dim_K V=2r$, and $(V,T,B)$ is semilinear symplectic;
 \item $T$ is irreducible and $v\ne0$;
 \item $B(v,T^jv)=0$ for $1\leq j<r$.
\end{enumerate}
Isomorphisms are $K$-linear isometries commuting with $T$ and carrying
the specified vector to the specified vector. All these quadruples
have trivial automorphism group.
\end{proposition}
\begin{proof}
We first recover the coefficients from a quadruple, then construct
the form from an atom and verify that the two constructions are inverse.
Start with a quadruple. Irreducibility makes every nonzero
vector cyclic: the span of all its iterates is a nonzero invariant
subspace, and the first linear dependence gives its cyclic relation. Put $m=2r$, $e_i=T^iv$, and let $\widehat F$ be its monic
annihilator. Set $k=B(v,T^rv)$. The vectors $e_0,\ldots,e_r$ would
span a totally isotropic space of dimension $r+1$ if $k=0$, so $k\ne0$.
The matrix of $B$ on the cyclic basis has the block form
\begin{equation}\label{appscalar:eq:gram}
 \begin{pmatrix}0&U\\-U^{\mathsf T}&0\end{pmatrix},
 \qquad U\text{ upper triangular},\quad U_{ii}=\tau^i(k)
 \quad(0\leq i<r).
\end{equation}
Pairing $\widehat F(T)v=0$ with $e_r$ gives
\begin{equation}\label{appscalar:eq:qzero}
 \widehat F_0=\tau^r(k)/k.
\end{equation}

Let $\lambda$ be as in Lemma~\ref{appscalar:lem:dual} and let
$\iota(x)=B(x,-)$. This map intertwines $T$ and $T^*$, and
\[
 \iota(e_{r-1})=\tau^{r-1}(k)\lambda.
\]
The annihilator of $e_{r-1}$ has coefficients $\tau^{r-1}(\widehat F_i)$.
Comparing its scalar transform with \eqref{appscalar:eq:dualpoly}, and using
\eqref{appscalar:eq:qzero}, yields
\begin{equation}\label{appscalar:eq:coefficient-symmetry}
 \widehat F_i\tau^i(k)=\tau^{i-r}(\widehat F_{2r-i})\tau^r(k)
 \qquad(0\leq i\leq2r).
\end{equation}
Set
\[
 b_r=\tau^r(k)^{-1},\qquad
 b_j=b_r\widehat F_{r+j}\ (1\leq j<r),\qquad a=b_r\widehat F_r.
\]
Equation~\eqref{appscalar:eq:coefficient-symmetry} says exactly that
$b_r\widehat F_{r-j}=\tau^{-j}(b_j)$. Hence $b_r\widehat F$ belongs to the family.
It is an atom because its cyclic module is simple.

Conversely, start with an atom $F$ in the family and put
$\widehat F=b_r^{-1}F$. Let $V=R/R\widehat F$, with $T$ induced by left multiplication
by $t$, and $v$ the class of $1$. Since $\widehat F_0\ne0$, $T$ is invertible;
since $\widehat F$ is an atom, it is irreducible. Put
\[
 k=\tau^{-r}(b_r^{-1}),\qquad
 \lambda(e_i)=\delta_{i,2r-1}.
\]
The coefficient relations of $F$ imply
\eqref{appscalar:eq:qzero} and \eqref{appscalar:eq:coefficient-symmetry}.
Lemma~\ref{appscalar:lem:dual} therefore shows that the assignment
\begin{equation}\label{appscalar:eq:iota}
 \iota(v)=k(T^*)^{1-r}\lambda
\end{equation}
extends to a $K$-linear map $\iota:V\longrightarrow V^*$ intertwining
$T$ and $T^*$. Define $B(x,y)=\iota(x)(y)$.
It satisfies \eqref{appscalar:eq:invariance}, and directly from \eqref{appscalar:eq:iota},
\begin{equation}\label{appscalar:eq:first-row}
 B(v,T^iv)=k\,\tau^{1-r}
 \bigl(\lambda(T^{i+r-1}v)\bigr).
\end{equation}
Thus these entries vanish for $0\leq i<r$ and equal $k$ for $i=r$.

For completeness, alternation also follows directly. Both $B$ and
its transpose satisfy \eqref{appscalar:eq:invariance}. We have
$B(e_{r-1},e_j)=\tau^{r-1}(k)\delta_{j,2r-1}$.
Formula~\eqref{appscalar:eq:first-row} gives $B(e_j,e_{r-1})=0$ for
$0\leq j<2r-1$. For the last entry, use
\[
 \lambda(T^{-1}v)=-\tau^{-1}(\widehat F_0^{-1})
\]
and \eqref{appscalar:eq:qzero} to obtain
$B(e_{2r-1},e_{r-1})=-\tau^{r-1}(k)$.
The transpose is therefore $-B$ on the row indexed by $e_{r-1}$.
Since $e_{r-1}$ is cyclic, invariance implies $B^{\mathsf T}=-B$
everywhere. In odd characteristic this implies alternation.
In characteristic two, skew symmetry alone would not suffice:
one must also check the diagonal. Formula~\eqref{appscalar:eq:first-row}
gives $B(e_0,e_0)=0$, and semilinear invariance propagates this
to $B(e_i,e_i)=\tau^i(B(e_0,e_0))=0$ for the cyclic basis
$e_i=T^ie_0$. Together with skew symmetry this proves
$B(v,v)=0$ for every $v$, also in characteristic two.
Its matrix has form \eqref{appscalar:eq:gram}, so it is nondegenerate.

The same formulas show uniqueness: the intertwining map associated
with any such form must send $e_{r-1}$ to
$\tau^{r-1}(k)\lambda$, and this determines it on a cyclic basis.
Thus the two constructions are inverse. Finally, an automorphism
fixing $v$ and commuting with $T$ fixes the entire cyclic basis.
\end{proof}

\subsection{Descent and the scalar geometric fiber}
For scalar cyclic modules the irreducible-norm criterion is
Lemma~\ref{lem:atom} with $s=1$. We recall the descent formulas
to fix the inverse and Frobenius conventions in the scalar proof.
Fix a standard symplectic space of dimension $2r$ over $\F_P$,
extend it to $K$, and denote its algebraic symplectic group by
$\mathbf G$. Write $\Phi$ for the $P$-power Frobenius.
Every operator in Proposition~\ref{appscalar:prop:cyclic} has the form
$T=A\Phi$ with $A\in\mathbf G(\F_Q)$.

Choose $h\in\mathbf G(\overline{\F}_P)$ such that
\begin{equation}\label{appscalar:eq:lang}
 A=h^{-1}\Phi(h),\qquad g=\Phi^H(h)h^{-1}.
\end{equation}
Lang's theorem provides $h$. Since $\Phi^H(A)=A$, the element $g$
belongs to $\mathbf G(\F_P)$. Moreover,
\[
 g=h\bigl(A\Phi(A)\cdots\Phi^{H-1}(A)\bigr)h^{-1}.
\]
This is the Shintani correspondence between twisted conjugacy classes
over $\F_Q$ and conjugacy classes over $\F_P$; see
\cite{DM85,DMbook}. It preserves centralizers. More
explicitly, conjugation by $h$ identifies
\begin{equation}\label{appscalar:eq:centralizer}
 \{D\in\mathbf G(\F_Q):D A=A\Phi(D)\}
 \simeq C_{\mathbf G(\F_P)}(g).
\end{equation}
The equality follows by imposing, on $hDh^{-1}$, both
$\Phi$-rationality and commutation with $g$.

By Lemma~\ref{lem:atom}, the irreducible operators
correspond precisely to the classes of elements $g$ with irreducible
characteristic polynomial. Such a polynomial is self-reciprocal.
For every irreducible self-reciprocal polynomial of degree $2r$
there is exactly one such symplectic conjugacy class, and
\begin{equation}\label{appscalar:eq:torus-size}
 |C_{\mathbf G(\F_P)}(g)|=P^r+1.
\end{equation}
To see this, realize the space as $E=\F_{P^{2r}}$, with $g$ acting
by multiplication by a root $\alpha$ of the polynomial. Then
$\alpha^{P^r}=\alpha^{-1}$, and an invariant alternating form is
\[
 B_\eta(x,y)=\Tr_{E/\F_P}(\eta x y^{P^r}),
 \qquad \eta^{P^r}=-\eta,\quad\eta\ne0.
\]
In characteristic two one may take any nonzero
$\eta\in\F_{P^r}$. The form is alternating because
$\eta x x^{P^r}\in\F_{P^r}$ and its trace from $E$ to
$\F_{P^r}$ is zero. It is nondegenerate by the nondegenerate
field-trace pairing. Thus this construction does not require
division by two.
All such forms are equivalent under multiplication by $E^\times$,
by surjectivity of $N_{E/\F_{P^r}}$. Their isometry centralizer is
the norm-one subgroup of $E^\times$, of order $P^r+1$.

The descent just recalled reduces a norm fiber to one semilinear
symplectic isomorphism class. We now count the vectors satisfying
the pairing conditions in Proposition~\ref{appscalar:prop:cyclic} inside
that class. Passing to lines produces a Coxeter variety; the
centralizer accounts for the isomorphisms that give the same
coefficient tuple.

Let $B$ now denote the standard form over $\F_P$. Define
\begin{equation}\label{appscalar:eq:coxeter-model}
 \cX_r=\left\{[w]\in\mathbb P^{2r-1}_{\overline{\F}_P}:
 B(w,\Phi^jw)=0\ (1\leq j<r),\quad
 B(w,\Phi^rw)\ne0\right\}.
\end{equation}
This is the cyclic-line model of a Coxeter Deligne--Lusztig variety
for $\Sp_{2r}$. The associated complete isotropic flag is
\[
 U_i=\operatorname{span}(w,\Phi w,\ldots,\Phi^{i-1}w),
 \qquad 1\leq i\leq r.
\]
The Gram matrix of $w,\Phi w,\ldots,\Phi^{2r-1}w$ has form
\eqref{appscalar:eq:gram}, so these vectors are independent. The successive
Frobenius incidence relations for the flag give the relative
position of a Coxeter element; conversely its first line recovers
the displayed flag. Thus this model has the usual Coxeter
cohomology. Choosing the reversed Coxeter convention does not change
that cohomology; see \cite[Theorem~6.1 and \S7.3]{Lusztig}.

\begin{proposition}\label{appscalar:prop:geometric-fiber}
Fix an irreducible conjugacy class $g\in\Sp_{2r}(\F_P)$.
The number of polynomials corresponding to this class is
\begin{equation}\label{appscalar:eq:geometric-fiber}
 \frac{Q-1}{P^r+1}\,\#\Fix(g^{-1}\Phi^H;\cX_r).
\end{equation}
\end{proposition}
\begin{proof}
Take its semilinear representative $T=A\Phi$ and $h$ as in
\eqref{appscalar:eq:lang}. Under $w=hv$, the identities
$hT=\Phi h$ and $h\in\mathbf G$ transform the cyclic-vector
conditions into \eqref{appscalar:eq:coxeter-model}. Also,
$v\in\F_Q^{2r}$ if and only if $\Phi^H(w)=gw$.
Projective fixed points therefore correspond to the $K$-lines of
admissible vectors. Each line has $Q-1$ nonzero vectors; this can
also be seen by scalar Hilbert 90 for the twisted rational structure.
The semilinear centralizer acts freely on these vectors, since a
centralizing element fixing a cyclic vector is the identity.
Proposition~\ref{appscalar:prop:cyclic} and
\eqref{appscalar:eq:centralizer}--\eqref{appscalar:eq:torus-size} give
\eqref{appscalar:eq:geometric-fiber}.
\end{proof}

\subsection{Coxeter cohomology and the twisted point count}\label{appscalar:sec:pointcount}

It remains to evaluate the twisted fixed-point count in
\eqref{appscalar:eq:geometric-fiber}. We separate the two inputs: the
Frobenius eigenvalues on Coxeter cohomology, and the character
values at the regular elliptic element. Their cohomological
signs cancel, leaving two geometric sums.

Fix a prime $\ell$ different from the characteristic. We use
compactly supported $\overline{\mathbb Q}_\ell$-cohomology of
$\cX_r$. We write $\Phi$ on cohomology for the pullback $\Phi^*$,
and let the finite group act by $g\mapsto(g^{-1})^*$.
The pullback of $g^{-1}\Phi^H$ therefore contributes the
character value at $g$. Both $g$ and $g^{-1}$ are regular in the same rational Coxeter torus.
For any trivial-torus Deligne--Lusztig character the value
on this locus depends only on the torus type, so the
uniform projection argument of
Lemma~\ref{lem:full-flag-coefficients} gives the same
unipotent character values for both elements. All traces are taken in the
characteristic-zero coefficient field, not in $K$.

\begin{lemma}[Coxeter cohomology]\label{appscalar:lem:coxeter-cohomology}
There are irreducible unipotent representations $A_i$ for
$0\leq i\leq r$, and $B_j$ for $0\leq j\leq r-2$, such that
$H_c^{r+i}(\cX_r)=A_i\oplus B_i$ for $0\leq i\leq r-2$,
and $H_c^{2r-1}=A_{r-1}$, $H_c^{2r}=A_r$.
All other groups vanish. Frobenius is semisimple and acts by
$P^i$ on $A_i$ and by $-P^{j+1}$ on $B_j$.
All the displayed constituents are mutually non-isomorphic.
\end{lemma}
\begin{proof}
For \(r\ge2\), apply \cite[Theorem~6.1 and \S7.3, p.~146]{Lusztig}
to the ordinary split Frobenius, with \(d=\delta=1\).
The columns of the \(B_r/C_r\) row start in degree \(r\).
The column for degree \(r+i\) gives \(P^i,-P^{i+1}\) for
\(0\le i\le r-2\), and the last two columns give
\(P^{r-1},P^r\), respectively. For \(r=1\), use
\(\cX_1=\mathbb P^1\setminus\mathbb P^1(\F_P)\) and the
compactly supported cohomology sequence of the complement.
The quotient of the permutation module on
\(\mathbb P^1(\F_P)\) by the constants is the degree-one
Steinberg constituent with eigenvalue \(1\). Degree two is
the trivial constituent with eigenvalue \(P\).
\end{proof}

\begin{lemma}\label{appscalar:lem:character-values}
If \(g\in\Sp_{2r}(\F_P)\) has irreducible characteristic polynomial,
then
\begin{equation}\label{appscalar:eq:character-values}
 A_i(g)=(-1)^{r+i},\qquad B_j(g)=(-1)^{r+j}.
\end{equation}
The same formulas hold at \(g^{-1}\).
\end{lemma}
\begin{proof}
The torus of \(g\) has the type of a Coxeter torus. By
\cite[Corollary~6.16]{Lusztig}, for each of these unipotent
characters \(\rho\), its value at \(g\) is
\(\langle \rho,R_c\rangle\), where \(R_c\) is the alternating
character of the Coxeter cohomology. Each constituent occurs
in precisely one degree by Lemma~\ref{appscalar:lem:coxeter-cohomology}.
Its coefficient in \(R_c\) is therefore the sign of that degree.
The same applies at \(g^{-1}\), which is regular in the same
torus. In rank one the same values also follow directly from
the projective-line permutation character.
\end{proof}

\begin{proposition}\label{appscalar:prop:pointcount}
For every such $g$ and every $H\geq1$,
\begin{equation}\label{appscalar:eq:pointcount}
 \#\Fix(g^{-1}\Phi^H;\cX_r)
 =\sum_{i=0}^r Q^i+(-1)^H\sum_{i=1}^{r-1}Q^i.
\end{equation}
In particular this number is independent of the irreducible
characteristic polynomial of $g$.
\end{proposition}
\begin{proof}
The action of $g$ commutes with Frobenius. The fixed-point trace
formula, followed by Lemmas~\ref{appscalar:lem:coxeter-cohomology} and
\ref{appscalar:lem:character-values}, gives
\begin{align*}
 \#\Fix(g^{-1}\Phi^H;\cX_r)
 &=\sum_{i=0}^r(-1)^{r+i}P^{iH}A_i(g)\\
 &\quad+\sum_{j=0}^{r-2}(-1)^{r+j}(-P^{j+1})^H B_j(g)\\
 &=\sum_{i=0}^r Q^i+(-1)^H\sum_{j=0}^{r-2}Q^{j+1}.
\end{align*}
This is \eqref{appscalar:eq:pointcount}.
\end{proof}

\subsection{Completion and the shared arithmetic extensions}
\begin{proof}[Proof of Theorem~\ref{appscalar:thm:fibers}]
Proposition~\ref{appscalar:prop:pointcount} gives
\[
 (Q-1)\#\Fix(g^{-1}\Phi^H;\cX_r)
 =(Q+(-1)^H)(Q^r-(-1)^H).
\]
Combining this with Proposition~\ref{appscalar:prop:geometric-fiber}
proves the scalar fiber formula directly. Summing over the
$S_P(2r)$ possible norm polynomials gives
\eqref{eq:scalar-total}. The norm-one-group M\"obius argument
in the proof of Theorem~\ref{thm:main} evaluates $S_P(2r)$
without using the general block count.
\end{proof}

For a different generator $\tau$, apply the rational flag
coprime-power argument of Lemma~\ref{lem:powers} and
Section~\ref{sec:generator}. In the scalar case the cyclic line
determines the complete isotropic flag, so this argument applies
to the same incidence condition as the Coxeter cyclic-line model.
For $t=x^n$, the induction and binomial arguments of
Section~\ref{sec:original-proof} apply with $N=r$.
These steps give the generator and original-variable conclusions
for the scalar family without repeating either arithmetic proof.

\section*{Statements and Declarations}
\noindent\textbf{Data availability.}
No external datasets were used. Supplementary computational checks
were not required for the mathematical proofs.

\medskip
\noindent\textbf{AI Declaration.}
The authors used OpenAI Codex with the GPT-6.1 Sol and GPT-6.2 Sol models
to assist with exploring proof strategies, developing arguments in
the proofs, writing code for finite-field and Hecke-algebra checks,
checking bibliographic information, and drafting and revising the
manuscript. The authors take full responsibility for verifying all
AI-assisted material and for the mathematical content, computations,
references, and final text.

\medskip
\noindent\textbf{Use of Mathematical Software.}
The authors used Python and SymPy and ran C++ programs for
supplementary consistency checks. The proofs are independent of
these checks.

\end{document}